\documentclass[]{article}

\usepackage{amsmath, amssymb}
\usepackage{enumerate}
\usepackage{enumitem}
\usepackage{graphicx}
\usepackage{float}
\usepackage{hyperref}
\usepackage{verbatim}
\usepackage{amssymb}
\usepackage{xcolor}
\usepackage{amsthm}
\usepackage{amssymb}
\usepackage{verbatim}
\usepackage{geometry}
\usepackage{comment}
\usepackage{mathtools}
\usepackage{mathrsfs}
\def\R{{\mathbb R}}
\def\N{{\mathbb N}}

\def\T{{\mathbb{T}}}

\def\ds{\displaystyle}

\def\dx{{\rm d}x}

\newcommand{\ud}{{\rm{d}}}

\newcommand{\BV}{{\rm{BV\,}}}
\renewcommand{\leq}{\leqslant}                 
\renewcommand{\geq}{\geqslant}
\renewcommand{\tilde}{\widetilde}

\renewcommand{\O}{\mathcal{O}}    
             
 \newtheorem{theorem}{Theorem}[section]
 \newtheorem{remark}[theorem]{Remark}

 \newtheorem{lemma}[theorem]{Lemma}
 \newtheorem{corollary}[theorem]{Corollary}

 \newtheorem{proposition}[theorem]{Proposition}
 
 \numberwithin{equation}{section}

\title{Carleman estimates for the $1$d wave equation with $\BV$ speeds and applications to inverse problems
\footnote{Financial support. S.E. is partially supported by the ANR projects TRECOS ANR 20-CE40-0009, NumOpTes ANR-22-CE46-0005 and CHAT ANR-24-CE40-5470, and the MathAmSud project SCIPinPDEs 51749UC. Part of this work was done while S.E. was visiting Universidad Técnica Federico Santa Mar\'{\i}a, and S.E. acknowledges Universidad Técnica Federico Santa Mar\'{\i}a for providing a nice and fruithful working environnement. 
A.M. is partially supported by Proyecto Interno USM 2025 PI-LIR-25-14.
}
}

\author{
	Sylvain \textsc{Ervedoza}\footnote{Institut de Mathématiques de Bordeaux, UMR 5251, Université de Bordeaux, CNRS, Bordeaux INP, F-33400 Talence, France,  
\texttt{sylvain.ervedoza@math.u-bordeaux.fr}}, 
	\and
	Alex \textsc{Imba}\footnote{Universidad San Francisco de Quito USFQ, Colegio de Ciencias e Ingenier\'ias, Campus Cumbayá, Casilla Postal 17-1200-841, Quito 170901, Ecuador, \texttt{aimba@usfq.edu.ec}},
	\and
	Alberto \textsc{Mercado}\footnote{Departamento de Matemática, Universidad Técnica Federico Santa Mar\'{\i}a,
    Avenida Espa\~na 1680, Casilla 110-V, Valparaíso 2390123, Chile, \texttt{alberto.mercado@usm.cl}}, 
	\and
	Axel \textsc{Osses}\footnote{Departamento de Ingenier\'{\i}a Matem\'atica and Center for Mathematical Modeling, Universidad de Chile, FCFM Campus Beauchef, Avenida Beauchef 851, Santiago 8370456, Santiago, Chile,  
\texttt{axosses@dim.uchile.cl}}
} 

\begin{document}
\maketitle
\begin{abstract}
In this article, we study a one-dimensional wave equation  with speed $a\in \BV(0,L)$. We prove  
Carleman estimates with an observation at $x=L$ under the hypotheses $a \in \BV$ and $a$ having $W^{1,1}$ 
regularity in a neighborhood of $L$. We apply these estimates to obtain Lipschitz stability for the inverse problem
of recovering a zero-order coefficient in the equation. The applied strategy consist in proving the stated estimates 
for the case of smooth coefficients in an uniform way and then taking the limit. This approach does not require 
a deep analysis of the regularity of the solutions near sets where the coefficients are singular, avoiding numbers 
of technical difficulties.
\end{abstract}


\setcounter{tocdepth}{1}

\section{Introduction}
\label{Sec-Introduction}

In this article, we study the $1$d wave equation in a bounded  space interval
$(0,L)$, with  $L>0$, and in a finite horizon of time $T>0$:
\begin{equation}
	\label{Eq-1dWave}
		\left\{ 
			\begin{array}{ll}
				\partial_{tt} y - \partial_{x} (a^2 \partial_x y) = f,\quad & (t,x) \in (0,T) \times (0,L), 
				\\
				y(t, 0) = y(t, L) = 0, \quad & t \in (0,T), 
				\\ 
				(y(0, x), \partial_t y(0,x)) = (y_0(x), y_1(x)), \quad  & x \in (0,L). 
			\end{array}
		\right.
\end{equation}
Here, $y = y(t,x)$ denotes the state, $a$ is the  wave speed, that we will assume to depend only on $x$, $f = f(t,x)$ is a source term, and $(y_0, y_1)$ is the initial datum. 

For the well-posedness of the system \eqref{Eq-1dWave}, one typically assumes that $(y_0, y_1) \in H^1_0(0,L) \times L^2(0,L)$, $f \in L^1(0,T; L^2(0,L))$, and $a \in L^\infty(0,L)$ 
with $a \geq a_\textrm{inf} >0$ a.e., 
in which case the solution $y$ of \eqref{Eq-1dWave} belongs to 
$\mathscr{C}^0([0,T]; H^1_0(0,L)) \cap \mathscr{C}^1([0,T]; L^2(0,L))$ (see \cite{dautray2000mathematical5}). 
We will always assume at least those assumptions on $(y_0, y_1)$, $f$, and $a$, but as we shall see, we will  need additional properties, in particular on $a$, in order to obtain the desired estimates. 

We are interested in the derivation of Carleman-type estimates for \eqref{Eq-1dWave} 
entailing observability of the state $y$ with coefficients $a$ 
having the lowest possible regularity. 
In fact,  we will assume that $a$ is a bounded variation function in $(0,L)$ (i.e. $a \in \BV(0,L)$), and that it is locally $W^{1,1}$ in a neighborhood of $x =L$. In this case, 
we state in our main result (Theorem \ref{Thm-Main}) a Carleman inequality and an observability type inequality. This type of observability with weights in particular
implies the classical observability of the state: there exists a constant $C$, such that any solution $y$ of \eqref{Eq-1dWave} with $(y_0, y_1) \in H^1_0(0,L) \times L^2(0,L)$ and $f \in L^1(0,T; L^2(0,L))$ satisfies (see \cite{lionsHUM} for the classical result for a constant coefficient $a$)
\begin{equation}
	\label{Obs-1d}
	\| y_0\|_{H^1_0(0,L)} + \| y_1\|_{L^2(0,L)} \leq C \left( \| \partial_x y(\cdot, L)\|_{L^2(0,T)} + \| f\|_{L^1(0,T; L^2(0,L))}\right).
\end{equation}
Such property strongly depends on the geometry, here characterized by $T$, $L$, and the speed $a$, and typically requires that 
\begin{equation}
	\label{Time-Cond-for-Obs}
	  T > 2 \int_0^L \frac{1}{a(x)} \dx. 
\end{equation}
In fact, property \eqref{Obs-1d} is well-known for 
smooth coefficients, say $a\in W^{1,\infty}(0,L)$ 
as mentioned in \cite{Fanelli-Zuazua} and,
 as noted in \cite{fernandez2002null}, it was already known that sidewise 
energy estimates allow to derive such property for  $a \in \BV(0,L)$. 
This is almost sharp since the observability 
property \eqref{Obs-1d} may fail for $a$ of H\"older 
regularity, see \cite{Castro-Zuazua-2003-I,Castro-Zuazua-2003-II}  where counterexamples of 
highly oscillating 
H\"older coefficients of type $C^{0,\alpha}$  have been established for $
\alpha<1$. 
A more detailed discussion concerning the regularity of the main coefficient $a$, proving the 
observability property for $a$ in a Zygmund type class, 
coinciding with the Besov space $B^1_{1,\infty}$, see 
\cite{Fanelli-Zuazua}.

 More recently, in our 
article \cite{EIMO-2026-I}, we have managed to show the 
observability property \eqref{Obs-1d} for coefficients 
$ a\in L^\infty(0,L)$, positive and Lipschitz close to $x=L$ and which can be 
extended in an interval of the form 
$[-\varepsilon, L + \varepsilon]$ for some $\varepsilon >0$ in such a way that for some $x_0 < - \varepsilon$ and $\beta \in [0,2)$,

\begin{equation}
\left(\frac{(x-x_0)^\beta}{a(x)}\right)'\ge 0 \quad\text{in}\quad \mathscr{D}' (-\varepsilon, L+\varepsilon)
\end{equation}
where $a'$ has to be understood as the derivative of $a$ in the   distributional  
sense. This corresponds to a Herglotz-type condition for the velocity \cite{Herglotz1905,Stefanov2012Multiwave} and it has been already considered for piecewise continuous radial velocities in the sense of distributions in the study of some radially dependent elasticity inverse problems in \cite{IlmavirtaDeHoopKatsnelson2024}.

 Carleman estimates are very useful tools for obtaining 
 uniqueness, observability inequalities, and also 
 stability for coefficient inverse problems (see \cite{BaudouinDeBuhanErvedoza-2017,  baudouinGlobalCarlemanEstimate2007, Imanuvilov_2003,puel2011global}).
 The case of wave  equation with non-smooth main coefficient has been addressed mainly for
 the case of piecewise regular coefficients.
In dimension greater than one, the considered hypothesis 
typically considers monotonicity of the velocities and  geometric assumptions on the interfaces, see \cite{baudouinGlobalCarlemanEstimate2007,baudouinCarlemanEstimatesWave2022,BIMO,riahi2015stability}.
In dimension one, 
more general results have been obtained:
\cite{AlexImba2025} proved a Carleman estimate for the case 
of piecewise $C^2$ main coefficient
and obtained the stability of the inverse problem of the potential, without asking for monotonicity of the velocities, improving {related} results of the literature 
(see \cite{bellassouedCarlemanEstimatesApplications2017} 
and \cite{LouisRose2025}).

In this work, 
instead of dealing with the typical conjugated operator, 
we apply weighted sidewise energy estimates to obtain some Carleman-type inequalities. 
Indeed, in Theorem \ref{Thm-Main}, we establish a global inequality 
of Carleman type  for the solutions 
of \eqref{Eq-1dWave} with rough coefficients.
In Theorem \ref{Thm-Lipschitz-stability} we prove the  Lipschitz stability of 
the inverse problem
of retrieving a bounded time-independent potential  
from the equation, 
using the obtained estimates
and applying  techniques as in  references \cite{BaudouinDeBuhanErvedoza} 
and \cite{BaudouinDeBuhanErvedozaOsses2021}. 
  
  Let us also point out that Carleman estimates have been obtained in the context of parabolic equation with singular coefficient $a$, which also seem to indicate that the right condition should be $a \in \BV$
(see \cite{benabdallahCarlemanEstimatesOnedimensional2007,LeRousseau-JDE-2007} in the 1d case, 
\cite{le2011local,LernerLeRousseau-Anal-PDE-2013} in the 
multi-d setting). To our knowledge, this question has been 
untouched for wave type equations, in particular due to the 
fact that one expects geometric conditions to arise in the 
context of observability or Carleman type estimates in such 
cases. 

\bigskip

{\bf Outline.} The rest of the paper is organized as follows. In Section \ref{Sec-Main-Results} we summarize the principal theorems of the present study. In 
Section \ref{Sec-Carleman-Smooth} we   prove  the Carleman inequality of Theorem \ref{Thm-Main-Smooth} for a smooth 
principal coefficient $a\in \mathscr{C}^\infty([0,L])$. Then in Section 
\ref{Sec-TheCase-a-singular} the global Carleman inequality of Theorem \ref{Thm-Main} is established when $a$ belongs to 
$\BV(0,L)$  and has $W^{1,1}$ regularity in a neighborhood of $x = L$. Finally, in Section \ref{Sec-Inv-Pbs} we state the main result of Theorem 
\ref{Thm-Lipschitz-stability} for the inverse problem of recovering 
a bounded potential in the one-dimensional wave equation with a 
non-smooth velocity in $\BV(0,L)$.

{\bf AI Disclosure Statement.} No AI tools were used in the research, writing, analysis, or preparation of this article. The only use of AI was to generate this AI Disclosure Statement, which was produced using the free version of ChatGPT (OpenAI).

\section{Main results}\label{Sec-Main-Results}

Hereby, we propose to develop Carleman estimates for the $1$d wave equation \eqref{Eq-1dWave}  under the following assumptions on $a$:
\begin{align}
	\label{Classical-ass-a}
	& \exists\, a_{\inf} >0 \text{ and } a_{\sup} >0, \text{ such that } a_{\inf} \leq a \leq a_{\sup} \text{ in } (0,L),
	\\
	\label{Additional-Ass-a-1}
	& a \in \BV(0,L), 
    \\
    \label{Add-Reg-Ass-Close-to-L}
    & a \in W^{1, 1} \text{ in a neighborhood of $x=L$}.
\end{align}

Also note that when $a$ belongs to  $\BV(0,L)$, the normal trace $\partial_x y(\cdot, L)$ makes sense as a function in $L^2_{loc}$ for solutions $y$ of the wave
equation with $(y_0, y_1) \in H^1_0(0,L) \times L^2(0,L)$, $f \in L^1(0,T; L^2(0,L))$, see  \cite{fernandez2002null} or Lemma \ref{lemma-hidden-regularity} afterwards. This property is the admissibility property of the normal trace for the wave equation, also called hidden regularity property in the literature. In our context, we will furthermore need some stability estimate, with respect to $a$, on the trace of the normal derivative of  solutions of \eqref{Eq-1dWave}, which will require $a$ to be $W^{1,1}$ in a neighborhood of $x=L$, see Lemma \ref{Lemma-Conv-Normal-Trace}.

\subsection{Global Carleman type inequalities}

Let $\gamma_0 >0$ and define 
	\begin{equation}
		\label{Def-Gamma}
		\gamma(x) = \gamma_0 + \int_0^x \frac{1}{a(\tilde x)} \ud \tilde x, \quad x \in [0,L],
	\end{equation}
	and define the lateral dependence cone by
	\begin{equation}
		\label{Def-O-gamma}
		\O_\gamma = \{(t, x) \in \R \times (0,L), \, |t| \leq \gamma(x) \}.
	\end{equation}
We will say that a weight function $\varphi = \varphi(t,x)$ in {$\mathscr{C}^{1}(\overline\O_\gamma)$} is admissible if it satisfies 
	\begin{equation}
		\label{Cond-Varphi}
		\alpha = \inf_{\O_\gamma} \partial_x \varphi >0 
		\quad 
		\text{ and } \quad 
		\exists \beta \in (0,1) \text{ such that } \forall (t,x) \in \O_\gamma, \, |\partial_t \varphi(t,x)| \leq \beta |\partial_x \varphi(t,x)| a(x).
	\end{equation}
We start by proving the following result for smooth velocities:

\begin{theorem}
	\label{Thm-Main-Smooth}
 Let $a \in \mathscr{C}^\infty([0,L])$ satisfying assumptions 
\eqref{Classical-ass-a} and assume that $\varphi  {\, \in \mathscr{C}^{1}(\overline\O_\gamma)}$
    is admissible in the sense of condition \eqref{Cond-Varphi}. Then there exists $C_a>0$ such that for all $(y_0, y_1) \in H^1_0(0,L) \times L^2(0,L)$, for all $f \in L^2(\O_\gamma)$, any function $y$ solving
	\begin{equation}
		\label{Eq-1dWave-OGamma}
			\left\{ 
				\begin{array}{ll}
					\partial_{tt} y - \partial_{x} (a^2 \partial_x y) = f,\quad & (t,x) \in O_\gamma, 
				\\
					y(t, 0) = 0 \quad & (t,0) \in \partial \O_\gamma, 
				\\	
					y(t, L) = 0, \quad & (t,L) \in \partial \O_\gamma,	
				\\ 
					(y(0, x), \partial_t y(0,x)) = (y_0(x), y_1(x)), \quad  & x \in (0,L). 
				\end{array}
			\right.
	\end{equation}
	satisfies, for all $s \geq 1$, 
	\begin{multline}
		\label{Carleman-for-smooth}
		\iint_{(t,x) \in \O_\gamma} e^{2s\varphi} \left( s^2 \left|\partial_t y \right|^2 +s^2 a(x)^2\left|\partial_x y \right|^2 + s^4\left| y\right|^2    \right) \ud t \ud x 
		\\
		\leq 
		C_a	\iint_{(t,x) \in \O_\gamma} e^{2s\varphi} \left| f \right|^2 \ud t \ud x 
		+ C_a s \int_{(t,L) \in \partial \O_\gamma} e^{2s\varphi(t,L)} \left| \partial_x y (t,L)\right|^2 \ud t. 
	\end{multline}
	Moreover, the constant $C_a$ can be taken with explicit dependence  in $a$: 
	\begin{equation}
		\label{Dependence-C-a}
		C_a = C_0(a_{\inf}, a_{\sup},\alpha, \beta) \exp\left( 2 \int_0^L (\partial_x \log a)_+(x) \, \ud x\right), 
	\end{equation}
	where $C_0$ depends only on $a_{\inf}$, $a_{\sup}$, $\alpha$, and $ \beta$.

	Additionally, there also exists a constant $C_{a,0}>0$ such that for all $(y_0, y_1) \in H^1_0(0,L) \times L^2(0,L)$, for all $f \in L^2(\O_\gamma)$, any function $y$ solving \eqref{Eq-1dWave-OGamma} satisfies, for all $s \geq 1$,
	\begin{multline}
		\label{Carleman-est-at-t=0}
		s \int_0^L e^{2 s \varphi(0, x)} \left(|\partial_t y(0,x)|^2 + a^2 |\partial_x y(0,x)|^2 \right) \, \ud x 
		\\
		\leq C_{a,0} \iint_{(t,x) \in \O_\gamma} e^{2s\varphi} \left| f \right|^2 \ud t \ud x 
		+ C_{a,0} s \int_{(t,L) \in \partial \O_\gamma} e^{2s\varphi(t,L)} \left| \partial_x y (t,L)\right|^2 \ud t. 
	\end{multline}
	Here, the constant $C_{a,0}$ can be taken taken of the form 
	\begin{equation}
		\label{Dependence-C-0-a}
		C_{a,0} = C_{00}(a_{\inf}, a_{\sup},\alpha, \beta,  \| \varphi\|_{W^{1,\infty}(\O_\gamma)},\gamma_0) \exp\left( 2 \int_0^L (\partial_x \log a)_+\, \ud x\right).
	\end{equation}
	where $C_{00} $ is a constant that depends only on $a_{\inf}$, $a_{\sup}$, $\alpha$, $\beta$, $ \| \varphi\|_{W^{1,\infty}(\O_\gamma)}$, and $\gamma_0$.
\end{theorem}

\begin{remark}
	 For all $(y_0, y_1) \in H^1_0(0,L) \times L^2(0,L)$, for all $f \in L^2(\O_\gamma)$, a function $y$ solving \eqref{Eq-1dWave-OGamma} exists and is unique. Indeed, extend $f$ by $0$ in $\R \times (0,L)$, and call $\tilde y$ the unique solution of the wave equation 
	\begin{equation}
		\label{Wave-Eq-on-R}
			\left\{ 
				\begin{array}{ll}
					\partial_{tt} \tilde y - \partial_{x} (a^2 \partial_x \tilde y) = f,\quad & (t,x) \in \R \times (0,L), 
				\\
					\tilde y(t, 0) = \tilde y(t,L) = 0 \quad & t \in \R, 
				\\ 
					(\tilde y(0, x), \partial_t \tilde y(0,x)) = (y_0(x), y_1(x)), \quad  & x \in (0,L). 
				\end{array}
			\right.
	\end{equation}
	Then, $\tilde y$ solves \eqref{Eq-1dWave-OGamma}. This is the unique solution of \eqref{Eq-1dWave-OGamma} due to the cone of dependence of solutions of the wave equation and the shape of $\O_\gamma$. 

	Accordingly,  for all $(y_0, y_1) \in H^1_0(0,L) \times L^2(0,L)$, for all $f \in L^2(\O_\gamma)$, a function $y$ solving \eqref{Eq-1dWave-OGamma} exists and is unique, and it has the same regularities as the solution of the wave equation \eqref{Wave-Eq-on-R}.	
\end{remark}

While we refer to the estimate \eqref{Carleman-for-smooth} under the term Carleman estimates as it mimics the usual Carleman estimates for waves (see, e.g., \cite{FursikovImanuvilov,Klibanov2013,Imanuvilov-2002}, among many others), its proof rather consists of weighted sidewise energy estimates, and is thus closer to the one developed in \cite{Zuazua-1993-IHP}, except that we add weights in the usual proof. 

Also note that the powers in the Carleman parameter $s$ are higher than in the multi-d setting (cf \cite{FursikovImanuvilov,Imanuvilov-2002}). This is typical from the $1$d setting, in which the wave equation is a purely hyperbolic system. 

Another way to understand this gain is to analyse the symbol of the conjugated operator $e^{s\varphi}(\partial_{tt} - \partial_{x}(a^2 \partial_x \cdot))e^{-s\varphi} $, which is given $(i \tau - s \partial_t \varphi)^2 - a^2 (i\xi - s \partial_x \varphi)^2$ (here, $\tau$ and $\xi$ are respectively the Fourier variables corresponding to the variables $t$ and $x$). 
Accordingly, the second condition in \eqref{Cond-Varphi} implies that the symbol of the conjugated operator $e^{s\varphi}(\partial_{tt} - \partial_{x}(a^2 \partial_x \cdot)) e^{-s\varphi} $ never vanishes in $\O_\gamma$, i.e. that the conjugated operator is elliptic. We refer to \cite{Lebeau-LeRousseau-Robbiano} for a detailed discussion of Carleman estimates in terms of symbols. Note that here, however, since we want explicit dependences in terms of some parameters describing $a$, it seems extremely delicate to use a strategy based on microlocal analysis.

Typical choices of weight functions satisfying conditions \eqref{Cond-Varphi} are the following ones: 
\begin{align}
	\label{Def-varphi1}
	& \varphi_0(t,x) = \gamma(x)^2 - \beta t^2, \quad \text{ for } \beta \in (0,1), \quad (t,x) \in \O_\gamma,
	\\
	\label{Def-varphiEps}
	& \varphi_{1,\varepsilon}(t,x) = \gamma(x) - \beta \sqrt{t^2+ \varepsilon^2}, \quad \text{ for } \varepsilon >0 \text{ and } \beta \in (0,1), \quad (t,x) \in \O_\gamma.
\end{align}
Here, the parameter $\beta$ appearing in the definitions of these weights is such that Condition \eqref{Cond-Varphi} holds with this precise parameter $\beta$. 

Passing to the limit $\varepsilon \to 0$, we also expect that the choice 
\begin{equation}
	\label{Def-varphi0}
	\varphi_{1,0}(t,x) = \gamma(x) - \beta |t|,\quad \text{ for } \beta \in (0,1),  \quad (t,x) \in \O_\gamma, 
\end{equation}
is also allowed as a weight function in Theorem \ref{Thm-Carleman-Smooth}. This is indeed true, by passing to the limit $\varepsilon \to 0$ in the Carleman estimates \eqref{Carleman-for-smooth}--\eqref{Carleman-est-at-t=0} and using the fact that the sequence $\varphi_\varepsilon$ is uniformly bounded in $W^{1,\infty}(\O_\gamma)$. We will thus slightly abuse the denomination and say that $\varphi_{1,0}$ is admissible in the sense of Condition \eqref{Cond-Varphi}, even if this is not $\mathscr{C}^1(\O_\gamma)$.

We also propose the weight functions
\begin{align}
	\label{Def-varphi2}
	& \varphi_{2,\varepsilon}(t,x) = x - \beta a_{\inf} \sqrt{t^2 + \varepsilon^2}, \quad  \text{ for } \varepsilon >0 \text{ and } \beta \in (0,1), \quad (t,x) \in \O_\gamma, 
	\\ 
	\label{Def-varphi20}
	& \varphi_{2,0}(t,x)  = x - \beta a_{\inf} |t|, \quad \text{ for } \beta \in (0,1), \quad (t,x) \in \O_\gamma, 
\end{align}
which are both admissible in the Carleman estimates \eqref{Carleman-for-smooth}--\eqref{Carleman-est-at-t=0} (for $\varphi_{2,0}$, { as for the weight function $\varphi_{1,0}$, this is not $\mathscr{C}^1(\O_\gamma)$, but this is still an admissible Carleman weight by passing to the limit $\varepsilon \to 0$ in $\varphi_{2,\varepsilon}$}, thus justifying this slight abuse of denomination).

Compared to the previous weight functions, these have the advantages of being smooth, even if $a$ is not. 

We are then in a position to state our main result  for (possibly non smooth) velocities, satisfying only \eqref{Classical-ass-a}--\eqref{Additional-Ass-a-1}--\eqref{Add-Reg-Ass-Close-to-L}:
\begin{theorem}
	\label{Thm-Main}
	Let the velocity $a $ satisfy assumptions \eqref{Classical-ass-a}--\eqref{Additional-Ass-a-1}--\eqref{Add-Reg-Ass-Close-to-L}. Let $\gamma_0 >0$, and define $\gamma$ as in \eqref{Def-Gamma}, $\O_\gamma$ as in \eqref{Def-O-gamma}, and choose $\varphi$ as one of the  admissible weights in the sense of condition \eqref{Cond-Varphi} $\varphi_0$, $(\varphi_{1,\varepsilon})_{\varepsilon>0}$, $\varphi_{1,0}$, $(\varphi_{2,\varepsilon})_{\varepsilon>0}$, or $\varphi_{2,0}$ given by \eqref{Def-varphi1}--\eqref{Def-varphiEps}--\eqref{Def-varphi0}--\eqref{Def-varphi2}--\eqref{Def-varphi20}.

	Then there exists $K_a>0$ such that for all $(y_0, y_1) \in H^1_0(0,L) \times L^2(0,L)$, for all $f \in L^2(\O_\gamma)$, any function $y$ solving \eqref{Eq-1dWave-OGamma} satisfies: for all $s \geq 1$, 
	\begin{multline}
		\label{Full-Carleman}
		\iint_{(t,x) \in \O_\gamma} e^{2s\varphi} \left( s^2 \left|\partial_t y \right|^2 +s^2 a(x)^2\left|\partial_x y \right|^2 + s^4\left| y\right|^2    \right) \ud t \ud x 
		\\
		\leq 
		K_a	\iint_{(t,x) \in \O_\gamma} e^{2s\varphi} \left| f \right|^2 \ud t \ud x 
		+ K_a s \int_{(t,L) \in \partial \O_\gamma} e^{2s\varphi(t,L)} \left| \partial_x y (t,L)\right|^2 \ud t. 
	\end{multline}
	Moreover, the constant $K_a$ can be taken with explicit dependences in $a$: 
	\begin{equation}
		\label{Dependence-K-a}
		K_a = K_{0}(a_{\inf}, a_{\sup},\alpha, \beta) \exp\left( 2 \int_0^L (\partial_x \log a)_+\, \ud x\right), 
	\end{equation}
	where $K_{0}$ depends only on $a_{\inf}$, $a_{\sup}$, $\alpha$, and $ \beta$.
	%
	
    We also have the existence of a constant $K_{a,0}>0$ such that for all $(y_0, y_1) \in H^1_0(0,L) \times L^2(0,L)$, for all $f \in L^2(\O_\gamma)$, any function $y$ solving \eqref{Eq-1dWave-OGamma} satisfies, for all $s \geq 1$, 
	%
	\begin{multline}
		\label{Carleman-est-at-t=0-a-BV}
		s \int_0^L e^{2 s \varphi(0, x)} \left(|\partial_t y(0,x)|^2 + a^2 |\partial_x y(0,x)|^2 \right) \, \ud x 
		\\
		\leq K_{a,0} \iint_{(t,x) \in \O_\gamma} e^{2s\varphi} \left| f \right|^2 \ud t \ud x 
		+ K_{a,0} s \int_{(t,L) \in \partial \O_\gamma} e^{2s\varphi(t,L)} \left| \partial_x y (t,L)\right|^2 \ud t. 
	\end{multline}
	Here, the constant $K_{a,0}$ can be taken taken of the form 
	\begin{equation}
		\label{Dependence-K-0-a}
		K_{a,0} = K_{00}(a_{\inf}, a_{\sup},\alpha, \beta,  \| \varphi\|_{W^{1,\infty}(\O_\gamma)},\gamma_0) \exp\left( 2 \int_0^L (\partial_x \log a)_+\, \ud x\right).
	\end{equation}
	where $K_{00}$ is a constant that depends only on $a_{\inf}$, $a_{\sup}$, $\alpha$, $\beta$, $ \| \varphi\|_{W^{1,\infty}(\O_\gamma)}$, and $\gamma_0$.
\end{theorem}

The proof of Theorem \ref{Thm-Main} follows the one of the articles \cite{Dehman-Erv-2017,EIMO-2026-I} and is based on the following ingredients: 
\begin{itemize}
	\item Theorem \ref{Thm-Main-Smooth}, which states Carleman estimates for smooth coefficients $a$, with explicit dependences of the constants; 
	\item Approximating a speed $a$ satisfying \eqref{Classical-ass-a}--\eqref{Additional-Ass-a-1}--\eqref{Add-Reg-Ass-Close-to-L} by smooth coefficients and passing to the limit in those Carleman estimates. 
\end{itemize}

Let us point out that, to our best knowledge, this is the first time that one manages to prove Carleman estimates by regularizing the main coefficients and passing to the limit  in the context of hyperbolic equation. It would certainly be interesting to investigate if this strategy can be developed in higher dimensions, for instance on suitable multiplier type conditions and low regularity (  similar to the ones of the article \cite{EIMO-2026-I}). (In the context of parabolic equations, the work \cite{LeRousseau-JDE-2007} follows a similar approach in 1d, approximating $\BV$ coefficients by piecewise $\mathscr{C}^1$ functions.)

Also note that, in view of the work \cite{Fanelli-Zuazua} that manages to prove observability for functions $a \in L^\infty(0,L)$ satisfying
\[
	\sup_{h \in (0, L/2)} \left( \frac{1}{h} \int_{h}^{L-h} | a(x+h) + a(x-h) - 2a(x) |  dx \right) < \infty, 
\]
which is a Zygmund type class coinciding with the Besov space $B^1_{1, \infty}$, it is natural to expect that Theorem \ref{Thm-Main} can be extended to such Zygmund-class coefficients. So far, this is an open problem.

{ As mentioned in the introduction}, note that our results cover the case of discontinuous coefficients recently investigated in \cite{AlexImba2025} for inverse problems. Notably, we provide explicit observability time without requiring sign conditions on the jumps at discontinuities. This also represents a significant improvement over \cite{LouisRose2025}, where sign hypotheses were assumed.

\medskip

Such a Carleman estimate can be applied in many problems.
Concerning control problems, it allows to derive immediately observability estimates of the form \eqref{Obs-1d} for system \eqref{Eq-1dWave}, even in cases in which the wave operator $\partial_{tt} - \partial_{x} (a^2 \partial_x \cdot)$ is perturbed with lower order terms of the form $p_0 y + p_x \partial_x y + p_t \partial_t y$ with $p_0$, $p_x$ and $p_t$ in $L^\infty((0,T)\times (0,L))$ with a cost of observability depending on $(p_0, p_x, p_t)$ under the form $C \exp( C (\| p_0\|_{L^\infty}^{1/2}  + \| p_x\|_{L^\infty}+ \| p_t\|_{L^\infty} ))$. 
Such proof is classical when a Carleman estimate is available and is related to the powers of the Carleman parameter $s$ in \eqref{Full-Carleman}.
This observability property is dual to controllability properties, and thus can be used to obtain  global  exact controllability for semilinear systems, such as \cite{Zuazua-1993-IHP}. 

Also, this kind of estimate can be used to obtain stability for the inverse problem of recovering a time-independent coefficient of the equation. In the following, we will provide
an application to this type of problem 
of the Carleman estimates that we have obtained.

\subsection{Lipschitz stability of the inverse problem}

In this section, we consider  the wave equation:
\begin{equation}
	\label{problem:original:1d}
	\left\{ 
	\begin{array}{ll}
		\partial_{tt} v - \partial_x(a^2 \partial_x v)+ p v= g ,&(t,x)\in  (0,T)\times (0,L),
		\\
		v(t,0)=h_0(t), \ v(t,L)=h_L(t),& t\in (0,T),
		\\
		v(0,x)=v_0(x),\quad \partial_t v(0,x)=v_1(x),& x\in (0,L).
	\end{array}
	\right.
\end{equation}
We assume that the initial condition $(v_0, v_1)$, the boundary data $h_0$, 
$h_L$, the source term $g$,
and the velocity $a$ are known.  The inverse 
problem that we consider consists in identifying the 
potential $p$, assumed to depend only on the 
space variable $x \in (0,L)$,  from the 
measurement of the normal trace 
$\partial_x v(\cdot,L)$.

This is by now a classical problem when the 
velocity $a$ is Lipschitz and satisfies suitable multiplier type conditions guaranteeing Carleman estimates (this is folklore, as the approach in \cite{ImanuvilovYamamoto2001} or \cite{BaudouinDeBuhanErvedoza} can be adapted directly from the Carleman estimate \cite[Theorem 1.4]{BaudouinDeBuhanErvedozaOsses2021}). In the following, we 
will thus only assume that $a$ satisfies \eqref{Classical-ass-a}--\eqref{Additional-Ass-a-1}--\eqref{Add-Reg-Ass-Close-to-L}. 

%
%
%

The following theorem establishes the Lipschitz stability for this inverse problem under suitable assumptions.  
\begin{theorem}[Lipschitz stability for the inverse problem]
	\label{Thm-Lipschitz-stability}
	Consider the wave equation \eqref{problem:original:1d} with main coefficient $a$ satisfying \eqref{Classical-ass-a}--\eqref{Additional-Ass-a-1}--\eqref{Add-Reg-Ass-Close-to-L}.
	
	Let  $p^* \in L^2(0,L)$, and denote by $v^*$ the corresponding solution of \eqref{problem:original:1d}. Assume that the following conditions hold:
	\begin{enumerate}
	    \item \textbf{Regularity}: 
		    \begin{equation}
		    	\label{Reg-Condition}
		        v^* \in H^1(0,T;L^\infty(0,L)). 
		    \end{equation}
	    \item \textbf{Non-vanishing condition:} the initial condition $v_0$ satisfies
			 \begin{equation}
			 	\label{Non-vanishing-Cond}
        				|v_0(x)| \geq \delta > 0 \quad \text{a.e. in } (0,T) \times (0,L).
			 \end{equation}
	    \item \textbf{Observability time}: The final time $T$ satisfies $T > \int_0^L \frac{1}{a(x)} \ud x$.
	\end{enumerate}

	Then, for any $m> \| p^*\|_{L^2(0,L)}$, there exists a constant $C > 0$ such that for any $p \in L^2(0,L)$ with $\|p \|_{L^2(0,L)} \leq m$, the following Lipschitz stability estimate holds:
	\begin{equation*}
		   \| p- p^* \|_{L^2(0,L)} \leq C \left\| \partial_x v(t,L) - \partial_x v^*(t,L) \right\|_{H^1(0,T)}, 
	\end{equation*}
	where $v$ is the solution of \eqref{problem:original:1d} with potential $p$.
\end{theorem}

\begin{remark}
	The assumptions of Theorem \ref{Thm-Lipschitz-stability} concern the regularity of the data $(v_0, v_1)$, $(h_0, h_L)$ and $g$ in an indirect manner through the regularity condition \eqref{Reg-Condition}. 
	
	The regularity condition \eqref{Reg-Condition} can be ensured by the following assumptions on the data: $(v_0,v_1) \in H^1(0,L) \times H^1(0,L)$, $(h_0, h_L) \in H^2(0,T)$, $g \in W^{1,1}(0,T; L^2(0,L))$, with $a^2 \partial_x v_0 \in H^1(0,L)$ and the compatibility conditions $v_0(0) = h_0(0)$, $v_0(L) = h_L(0)$, $v_1(0) = h_0'(0)$, $v_1(L) = h_L'(0)$. Indeed, in such case, one can prove (using admissibility for $a \in \BV(0,L)$, see \cite[Chapter 4]{Tucsnak-Weiss-Book}) that $\partial_t v \in \mathscr{C}^0([0,T]; H^1(0,L))$, hence $v \in H^1(0,T;L^\infty(0,L))$ by Sobolev's embedding. 
	
	Of course, the condition $a^2 \partial_x v_0 \in H^1(0,L)$ is rather restrictive when $a$ is only $\BV(0,L)$; when $a$ is piecewise smooth, it means that $v_0 \in H^2$ between each discontinuities, and that at each discontinuity $x_0$, $\partial_x v_0(x_0^-)$ and $\partial_x v_0(x_0^+)$ are suitably linked.
\end{remark}

The proof of Theorem \ref{Thm-Lipschitz-stability} follows the Bukhgeim-Klibanov method, exploiting the Carleman estimate \eqref{Carleman-est-at-t=0-a-BV}: see 
Section \ref{Sec-Inv-Pbs}.  
Moreover, one could give an algorithm to compute $p^*$ from the measurement of $\partial_x v^*(\cdot, L)$ on $(0,T)$ using the strategy of \cite{BaudouinDeBuhanErvedoza,BaudouinDeBuhanErvedoza-2017}. 
We also point out that the powers of the Carleman parameter in Theorem \ref{Thm-Main} are stronger than those used in those references,
and thus the convergence of the proposed algorithm 
can be improved (in terms of powers of $s$). 
\bigskip

\section{A Carleman estimate for smooth coefficients: proof of Theorem~\ref{Thm-Main-Smooth}}
\label{Sec-Carleman-Smooth}

The goal of this section is to prove Theorem \ref{Thm-Main-Smooth}, that we decompose in two main steps. 

The first step is the following one:

\begin{theorem}
	\label{Thm-Carleman-Smooth}
	Under the same assumptions as Theorem \ref{Thm-Main-Smooth}, the Carleman estimate \eqref{Carleman-for-smooth} holds true, and the constant $C_a$ in \eqref{Carleman-for-smooth} has the dependence indicated in \eqref{Dependence-C-a}.
\end{theorem}

\begin{proof}
	Let $a$ be a velocity in $\mathscr{C}^\infty([0,L])$  satisfying assumption \eqref{Classical-ass-a}. 

	Let $(y_0 , y_1) \in H^2\cap H^1_0(0,L) \times H^1_0(0,L)$ and $f \in H^1(\O_\gamma)$. In such case, the solution $y$ of \eqref{Eq-1dWave-OGamma} belongs to $H^2(\O_\gamma)$, which will be useful to justify the computations below.
	
	Let $\gamma$ be as in \eqref{Def-Gamma}, and $\varphi$ be as in \eqref{Cond-Varphi}. Set 
	\begin{equation}
		\label{Choice-delta}
		\delta = \frac{2}{3}  (1 - \beta) \alpha a_{\inf} . 
	\end{equation}

	Then, for $s \geq 1$, we define 
	$$
		F_s(x) 
		= 
		\frac{1}{2} 
		\int_{- \gamma(x)}^{\gamma(x)} 
			e^{ 2 s \varphi(t,x)} \left(|\partial_t y (t,x)|^2 + a(x)^2| \partial_x y(t,x)|^2 + \delta s^2 |y(t,x)|^2 \right)
		 \, \ud t, 
	$$
 	which represents the density of energy of waves in the interval $[-\gamma(x), \gamma(x)] \times \{ x\}$. 
	
	The idea of sidewise energy estimate is to look for the evolution of the quantity $F_s$ (usually with no weight). Let us then compute the derivative of $F_s$ with respect to $x$, we get:
	\begin{align}\label{dF-dx}
	\begin{aligned}
	\frac{\ud  F_s(x)}{\ud x} 
	=
	&\left.  \frac{\gamma'(x)}{2}e^{2s\varphi(t,x)} \left( \left|\partial_t y(t,x) \right|^2 +a(x)^2 \left|\partial_x y (t,x)\right|^2 + \delta s^2\left| y(t,x)\right|^2   \right)\right|_{t=\gamma(x)} 
	\\
	&\left.+\frac{\gamma'(x)}{2}e^{2s\varphi(t,x)} \left( \left|\partial_t y(t,x) \right|^2 +a(x)^2\left|\partial_x y (t,x)\right|^2 + \delta s^2\left| y(t,x)\right|^2   \right)\right|_{t=-\gamma(x)}
	\\
	&+ \int_{- \gamma(x)}^{\gamma(x)} e^{ 2 s \varphi(t,x)} s \partial_x \varphi  \left(|\partial_t y (t,x)|^2 + a(x)^2 |\partial_x y(t,x)|^2 + \delta s^2 |y(t,x)|^2 \right) \, \ud t\\
	&+ \int_{- \gamma(x)}^{\gamma(x)} e^{ 2 s \varphi(t,x)} \left( \partial_t y \partial_{tx}y + a(x)^2\partial_x y \partial_{xx} y \right)\, \ud t \\
	&+ \delta s^2\int_{- \gamma(x)}^{\gamma(x)} e^{ 2 s \varphi(t,x)}  y \partial_x y  \, \ud t +\frac{1}{2}   \int_{- \gamma(x)}^{\gamma(x)} e^{ 2 s \varphi(t,x)} \partial_x (a^2(x)) \left|\partial_x y \right|^2\, \ud t.  
	\end{aligned}
	\end{align}
	Let us estimate the fourth term in the right-hand side of \eqref{dF-dx}. First notice that using integration by parts we obtain
	\begin{align*}
		 \int_{- \gamma(x)}^{\gamma(x)} e^{ 2 s \varphi(t,x)}  \partial_t y \partial_{tx}y \, \ud t 
		 =
		  -2s \int_{- \gamma(x)}^{\gamma(x)} e^{2s\varphi} \partial_t \varphi \partial_ t y \partial_x y\, \ud t - \int_{- \gamma(x)}^{\gamma(x)}  e^{2s\varphi} \partial_{tt} y \partial_x y\, \ud t +  e^{2s\varphi} \partial_t y \partial_x y \Big|_{t=-\gamma(x)}^{t=\gamma(x)}.
	\end{align*}
	Using this computation and recalling that  $\partial_{tt} y - \partial_x(a(x)^2\partial_xy)= f $, we get
	\begin{align}\label{fourth-rhs-dFdx}
		\begin{aligned}
		\int_{- \gamma(x)}^{\gamma(x)} e^{ 2 s \varphi(t,x)} \left( \partial_t y \partial_{tx}y + a(x)^2\partial_x y \partial_{xx} y  \right)\, \ud t 
		=
		-2s \int_{- \gamma(x)}^{\gamma(x)} e^{2s\varphi} \partial_t \varphi \partial_ t y  \partial_x y\, \ud t +  e^{2s\varphi} \partial_t y \partial_x y \Big|_{t=-\gamma(x)}^{t=\gamma(x)} \\ - \int_{- \gamma(x)}^{\gamma(x)}  e^{2s\varphi (t,x)} \partial_x (a (x)^2) \left| \partial_ x y\right|^2\, \ud t 
	- \int_{- \gamma(x)}^{\gamma(x)}  e^{2s\varphi (t,x)} f \partial_x y \, \ud t .
		\end{aligned}
	\end{align}
	Moreover, using
	\begin{align*}
		\left| e^{2s\varphi} \partial_t y \partial_x y  \right| 
		\leq 
		\frac{1}{2 a(x)} e^{2s\varphi} \left( |\partial_t y |^2 + a(x)^2|\partial_x y|^2\right)
		= 
		\frac{\gamma'(x)}{2} e^{2s\varphi} \left( |\partial_t y |^2 + a(x)^2|\partial_x y|^2\right)
	\end{align*}
	 in  \eqref{fourth-rhs-dFdx},  we get
	\begin{align}\label{Df:dxbelow1}
 		\begin{aligned}
 			\frac{\ud  F_s(x)}{\ud x} \geq  
			&
			s \int_{- \gamma(x)}^{\gamma(x)} e^{ 2 s \varphi(t,x)}  \partial_x \varphi  \left(|\partial_t y (t,x)|^2 + a(x)^2 |\partial_x y(t,x)|^2 + \delta s^2 |y(t,x)|^2 \right) \, \ud t
			\\
	 		&
			-2s \int_{- \gamma(x)}^{\gamma(x)} e^{2s\varphi(t,x)} \partial_t \varphi \partial_ t y  \partial_x y\, \ud t  - \int_{- \gamma(x)}^{\gamma(x)}  e^{2s\varphi (t,x)} f \partial_x y \, \ud t  
			\\
			 &-\frac{1}{2}  \int_{- \gamma(x)}^{\gamma(x)} e^{ 2 s \varphi(t,x)} \partial_x (a(x)^2) \left|\partial_x y \right|^2\, \ud t
 		+ \delta s^2\int_{- \gamma(x)}^{\gamma(x)} e^{ 2 s \varphi(t,x)}  y \partial_x y  \, \ud t. 
 		\end{aligned}
	\end{align}
 	Let us remark that the first term in the right hand side of \eqref{Df:dxbelow1} is a positive term since  $\inf_{x\in (0,L)} \partial_x \varphi(x) = \alpha>0$. 
	Our goal is to show that the other terms in the right hand side are perturbative. 
	
	First, using Condition \eqref{Cond-Varphi} and Young's inequality we get
	\begin{align}\label{crossterm-estimate}
 		\begin{aligned}
 		\left| -2s \int_{- \gamma(x)}^{\gamma(x)} e^{2s\varphi(t,x)} \partial_t \varphi \partial_ t y  \partial_x y\, \ud t  \right| 
		&\leq 
		2 s  \beta \int_{-\gamma(x)}^{\gamma(x)} |\partial_x \varphi|  |\partial_t y| a |\partial_x y|\, \ud t
		\\ 
		& \leq 
		s \beta \int_{-\gamma(x)}^{\gamma(x)} \partial_x \varphi \left( |\partial_t y|^2 + a^2 |\partial_x y|^2\right)\, \ud t.
 		  \end{aligned}
 \end{align}
 
	Regarding the third term in the right-hand side of \eqref{Df:dxbelow1}, using Young's inequality again and the fact $a_{\inf} = \inf_{x\in (0,L)} a(x)$ and $\alpha = \inf_{x\in (0,L)} \partial_x \varphi(x)$ are positive, 
	 \begin{multline}\label{I2source1}
 		\left| -\int_{-\gamma(x)}^{\gamma(x)} e^{2s\varphi(t,x)} f \partial_x y\, \ud t \right|
		\\
		\leq \frac{3}{4 s (1-\beta)  \alpha a_{\inf}^2} \int_{-\gamma(x)}^{\gamma(x)} e^{2s\varphi(t,x)} |f|^2 \ud t 
		+ \frac{1- \beta}{3} s \int_{-\gamma(x)}^{\gamma(x)} e^{2s\varphi(t,x)} \partial_x \varphi a^2|\partial_x y|^2 \ud t .
	 \end{multline}

	 For the fourth term in the right-hand side of \eqref{Df:dxbelow1}, using  the definition of $F_s(x)$, and denoting  by $\left(\partial_x \log(a) \right)_{+}$ the positive part of $\partial_x \log(a))$, we get the following estimate:
	 \begin{equation}\label{I4below1}
	 	-\frac{1}{2}  \int_{- \gamma(x)}^{\gamma(x)} e^{ 2 s \varphi(t,x)} \partial_x (a^2) \left|\partial_x y \right|^2\, \ud t 
		\geq - 2 \left(\partial_x \log( a)\right)_{+} F_s(x). 
	 \end{equation}

	To estimate the fifth term in the right-hand side of \eqref{Df:dxbelow1}  we use Young's inequality, and we recall the choice of $\delta$ in \eqref{Choice-delta}: 
	 \begin{align}\nonumber
 		\left| \delta s^2\int_{- \gamma(x)}^{\gamma(x)} e^{ 2 s \varphi(t,x)}  y \partial_x y  \, \ud t \right| 		&
		\leq \int_{- \gamma(x)}^{\gamma(x)} \frac{\delta}{2 a \partial_x \varphi} e^{ 2 s \varphi(t,x)} \partial_x \varphi \left(s^3 |y|^2 +s a^2  |\partial_x y|^2 \right)\ud t
		\\
        \label{I4cross1}
 		& \leq \frac{1-\beta}{3} \int_{- \gamma(x)}^{\gamma(x)} e^{ 2 s \varphi(t,x)}\partial_x \varphi \left(s^3 |y|^2 +s a^2  |\partial_x y|^2 \right)\ud t.  
	 \end{align}
 
 	Combining the estimates obtained in \eqref{crossterm-estimate}, \eqref{I2source1}, \eqref{I4below1} and \eqref{I4cross1} and replacing them in the right hand side of \eqref{Df:dxbelow1} we readily obtain
	 \begin{align}
	 	\label{sidewise-Identity}
	 	\frac{\ud  F_s(x)}{\ud x} 
		\geq  
		&
		\frac{s (1 - \beta)}{3} \int_{- \gamma(x)}^{\gamma(x)} e^{ 2 s \varphi(t,x)}  \partial_x \varphi  \left(|\partial_t y (t,x)|^2 + a(x) |\partial_x y(t,x)|^2 + \delta s^2 |y(t,x)|^2 \right) \, \ud t
		\\
		&
 		-
		\frac{3}{4 s (1-\beta)  \alpha a_{\inf}^2}  \int_{-\gamma(x)}^{\gamma(x)} e^{2s\varphi(t,x)} |f|^2 \ud t 
		-  
		2\left(\partial_x \log(a)\right)_{+} F_s(x). 
		\notag
	 \end{align} 

	In view of \eqref{sidewise-Identity}, it is natural to introduce the function $A$ given by 
	$$
		A(x) = \exp \left( 2 \int_0^x (\partial_x \log(a))_+(\tilde x) \ud \tilde x \right),  \quad x \in [0,L], 
	$$
	and using $\partial_x \varphi \geq \alpha$ (recall Condition \eqref{Cond-Varphi}), we deduce from \eqref{sidewise-Identity} that 
	$$
		\frac{\ud}{\ud x} \left( F_s(x) A(x) \right)
		\geq 
		\frac{2 s (1 - \beta)}{3} \alpha F_s (x) A(x) 
		- 
		\frac{3 A(x) }{4 s (1-\beta)  \alpha a_{\inf}^2}  \int_{-\gamma(x)}^{\gamma(x)} e^{2s\varphi(t,x)} |f|^2 \ud t.
	$$
	Integrating this estimate between $0$ and $L$ we obtain  
	$$
		F_s(0) + \frac{2 s (1 - \beta)}{3} \alpha \int_0^L F_s ( x) A(x) \ud x 
		\leq 
		A(L)F_s(L) + \frac{3}{4 s(1 - \beta) \alpha a_{\inf}^2}  \iint_{\O_\gamma} e^{2 s \varphi} A(x) |f|^2\,  \ud t \ud x.
	$$
	Using that $F_s(0) \geq 0$, and that $A$ is increasing and bounded from below by $1$ and the expression of $F_s$, we get 
	\begin{multline*}
		\frac{2 s (1 - \beta)}{3} \alpha \iint_{\O_\gamma} e^{2 s \varphi}
			\left(
				|\partial_t y|^2 + a^2 |\partial_x y|^2 + s^2 \delta |y|^2
			\right)
			\, \ud t \ud x 
		\\
		\leq 
		e^{\ds 2 \int_0^L (\partial_x \log a)_+ \, dx} 
		\left(
			\int_{-\gamma(L)}^{\gamma(L)} e^{2 s \varphi(t, L)} a(L)^2 |\partial_x y(t,L)|^2\, \ud t	 
			+ 
			\frac{3}{2 (1 - \beta) \alpha a_{\inf}^2}  \frac{1}{s} \iint_{\O_\gamma} e^{2 s \varphi} |f|^2 \, \ud t \ud x
		\right).
	\end{multline*}
	
	This concludes the proof of Theorem \ref{Thm-Carleman-Smooth} when considering data $(y_0, y_1)$ in $H^2(0,L) \cap H^1_0(0,L) \times H^1_0(0,L)$ and source term $f \in H^1(\O_\gamma)$. The case of general data $(y_0, y_1) \in H^1_0(0,L) \times L^2(0,L)$ and source term $f \in L^2(\O_\gamma)$ can be obtained by an immediate density argument.
\end{proof}

We now explain how to further get an estimate on $(y, \partial_t y)|_{ t= 0}$ in this weighted norm. In order to do so, we use computations inspired by the proof of Theorem 2.5 in \cite{BaudouinDeBuhanErvedoza}:
\begin{corollary}
	\label{Cor-Data-in-0}
	Under the same assumptions as Theorem \ref{Thm-Main-Smooth}, the Carleman estimate \eqref{Carleman-est-at-t=0} holds true, and the constant $C_{a,0}$ in \eqref{Carleman-est-at-t=0} has the dependence indicated in \eqref{Dependence-C-0-a}.
\end{corollary}

\begin{proof}
	We simply develop a weighted energy argument.
	
	We will only consider smooth data, as a simple density argument then allows to derive the result for all data as in the proof of Theorem \ref{Thm-Carleman-Smooth}.
	
	We then introduce $\eta = \eta(t)$ a smooth cut-off function taking value $1$ in $t = 0$ and vanishing for $|t| \leq \gamma_0$ with $\| \partial_t \eta\|_{L^\infty} \leq 2/ \gamma_0$, and taking value in $[0,1]$. Then 
	\begin{align}
		 \int_0^L 
		& e^{2 s \varphi(0,x)} \left(|\partial_t y(0,x)|^2 + a^2 |\partial_x y(0,x)|^2 \right) \, \ud x
		\notag
		\\
		&= 
		\int_{-\gamma_0}^0 \frac{d}{dt} \left( \int_0^L \eta e^{2 s \varphi} (|\partial_t y|^2 + a^2 |\partial_x y|^2) \ud x\right) \ud t
		\notag
		\\
		& = 
		\int_{-\gamma_0}^0 \int_0^L \partial_t \eta e^{2 s \varphi} (|\partial_t y|^2 + a^2 |\partial_x y|^2) \ud x \ud t
		+ 
		2 s 	\int_{-\gamma_0}^0 \int_0^L \partial_t \varphi \eta e^{2 s \varphi} (|\partial_t y|^2 + a^2 |\partial_x y|^2) \ud x \ud t 
		\label{Computation-value-at-t=0}
		\\ 
		& 
		\quad +2 \int_{-\gamma_0}^0 \int_0^L \eta e^{2 s \varphi} (\partial_t y \partial_{tt} y + a^2 \partial_x y \partial_{x t} y) \ud x \ud t.
		\notag
	\end{align}
	The first two terms in \eqref{Computation-value-at-t=0} can be bounded as follows:
	\begin{multline*}
		\left| 
		\int_{-\gamma_0}^0 \int_0^L \partial_t \eta e^{2 s \varphi} (|\partial_t y|^2 + a^2 |\partial_x y|^2) \ud x \ud t
		+ 
		2 s 	\int_{-\gamma_0}^0 \int_0^L \partial_t \varphi \eta e^{2 s \varphi} (|\partial_t y|^2 + a^2 |\partial_x y|^2) \ud x \ud t
		\right|
		\\
		\leq 
		\left( \frac{2}{\gamma_0} + 2 \| \partial_t \varphi\|_{L^\infty(\O_\gamma)} \right)
		s 	\int_{\O_\gamma} e^{2 s \varphi} (|\partial_t y|^2 + a^2 |\partial_x y|^2) \ud x \ud t.
	\end{multline*}
	The last term in \eqref{Computation-value-at-t=0} can be estimated as follows. First remark that  
	\begin{multline*}
		\int_{-\gamma_0}^0 \int_0^L  \eta e^{2 s \varphi} (\partial_t y \partial_{tt} y + a^2 \partial_x y \partial_{x t} y) \ud x \ud t
		\\
		 = 
		\int_{-\gamma_0}^0 \int_0^L \eta e^{2 s \varphi} \partial_t y (\partial_{tt} y - \partial_x( a^2 \partial_x y ) ) \ud x \ud t
		- 
		2 s\int_{-\gamma_0}^0 \int_0^L \eta  \partial_x \varphi e^{2 s \varphi}  a^2 \partial_x y \partial_{t} y \ud x \ud t.		
	\end{multline*}
	It then comes immediately that 
	\begin{multline*}
		\left| 
		\int_{-\gamma_0}^0 \int_0^L \eta e^{2 s \varphi} (\partial_t y \partial_{tt} y + a^2 \partial_x y \partial_{x t} y) \ud x \ud t
		\right|
		\\
		\leq \frac{1}{2}\iint_{\O_\gamma} e^{2 s\varphi} \left( s |\partial_t y|^2 + \frac{1}{s} |f|^2 \right)\ud x \ud t
		+
		s \| \partial_x \varphi\|_{L^\infty(\O_\gamma)} a_{\sup}
		\iint_{\O_\gamma} e^{2 s\varphi} \left( s |\partial_t y|^2 + s a(x)^2 |\partial_x y|^2 \right)\ud x \ud t.
	\end{multline*}
	Putting together all these estimates, we obtain 
	$$
		s  \int_0^L 
		 e^{2 s \varphi(0,x)} \left(|\partial_t y(0,x)|^2 + a^2 |\partial_x y(0,x)|^2 \right) \, \ud x
		 \leq 
		 C \iint_{\O_\gamma} e^{2 s \varphi} \left(s^2 |\partial_t y|^2 + s^2 a^2 |\partial_x y|^2 + |f|^2 \right) \ud x \ud t, 
	$$
	for a constant $C$ that depends on $\gamma_0$, $a_{\sup}$ and $\|\varphi\|_{W^{1, \infty}(\O_\gamma)}$. The result follows by combining this estimate with Theorem \ref{Thm-Carleman-Smooth}
\end{proof}

The proof of Theorem \ref{Thm-Main-Smooth} then reduces to the combination of Theorem \ref{Thm-Carleman-Smooth} and Corollary \ref{Cor-Data-in-0}.

\section{A Carleman estimate for $\BV$ coefficients: proof of Theorem~\ref{Thm-Main}}
\label{Sec-TheCase-a-singular}

In this section our goal is to prove Theorem \ref{Thm-Main}, i.e. to deal with the case of a velocity $a$ satisfying assumptions \eqref{Classical-ass-a}--\eqref{Additional-Ass-a-1}.  The assumption \eqref{Add-Reg-Ass-Close-to-L} of $a$ being in $W^{1,1}$ in a neighborhood of $x = L$ is only needed in a few steps, and in particular Lemma \ref{Lemma-Conv-Normal-Trace} below. In this section, we will thus keep the standing assumption that $a$ satisfies assumptions \eqref{Classical-ass-a}--\eqref{Additional-Ass-a-1} and make it explicit when the assumption \eqref{Add-Reg-Ass-Close-to-L} is used.

As we said in the introduction, we will regularize this coefficient. First, we extend $a$ outside $(0,L)$ (still denoted the extension by $a$ to lighten notations) by the formula 
\begin{equation}
	\label{a-extension}
	a(x) = 
		\left\{ 
			\begin{array}{ll}	
				a(0^+) &\text{ for } x \leq 0,
				\\ 
				a(x) & \text{ for } x \in (0,L)
				\\
				a(L^-)  &\text{ for } x \geq L,
			\end{array}
		\right.
\end{equation}
where $a(0^+)$ and $a(L^-)$ are the traces of $a$ at $x=0$ and $x = L$, respectively,  which are well-defined since $a \in \BV (0,L)$ (see, for
exemple,  \cite[Chapter 5]{EvansGariepy2015}). Due to assumptions 
\eqref{Classical-ass-a}--\eqref{Add-Reg-Ass-Close-to-L},
the extension $a$ satisfies 
\begin{align}
	\label{Classical-ass-a-on-R}
	& \exists a_{\inf} >0 \text{ and } a_{\sup} >0, \text{ such that }  a_{\inf} \leq a \leq a_{\sup} \text{ in } (0,L),
	\\
	\label{Additional-Ass-a-R}
	& a \in \BV_{loc}(\R), \text{ and }a \in W^{1,1} \text{ in a neighborhood of $x = L$.}
\end{align}

We then consider a non-negative smooth function $\rho \in \mathscr{C}^\infty(\R)$, compactly supported in $(-1,1)$, symmetric and of mean value equal to $1$. For $n \in \N$, we set 
\begin{equation}
	\label{Def-a-n}
	a_n  = \rho_n * a, \text{ where } \rho_n(x) = 2^n \rho (2^n x), \quad x \in \R.
\end{equation}
It is classical that $a_n$ satisfies the following properties: 
\begin{proposition}[Properties of the sequence $(a_n)_{n \in \N}$]
	\label{Prop-a-n-and-a}
	With $a$ satisfying \eqref{Classical-ass-a}--\eqref{Additional-Ass-a-1} 
 and $(a_n)_{n \in \N}$ as in \eqref{Def-a-n}. 
	\begin{itemize}	
	\item for all $n \in \N$, $a_n \in \mathscr{C}^\infty(\R)$, and  
		$$
			a_{\inf} \leq a_n \leq a_{\sup} \text{ in } \R ; 
		$$
	\item the sequence $(a_n)_{n \in \N}$ converges strongly to $a$ in 
    $L^p(\R)$ for any $p \in [1, \infty)$;
	\item for all $n \in \N$, 
		$$
			\| a_n \|_{\BV(0,L)} \leq \|a\|_{\BV(0,L)} \quad \hbox{ and } \quad (\partial_x a_n)_+ \leq (\partial_x a)_+ *  \rho_n \quad \text{ in } \R,  
		$$
		  hence 
		$$
			\int_0^L (\partial_x \log a_n)_+ \, \ud x \leq \int_0^L (\partial_x \log a)_+ \, \ud x.
		$$
    \item If $a \in W^{1,1}$ in a neighborhood of $x = L$, the sequence $(a_n)_{n \in \N}$ converges to $a$ in $W^{1,1}$ in a neighborhood of $x = L$. 
	\end{itemize}
\end{proposition}

The proof of Proposition \ref{Prop-a-n-and-a} is classical and left to the reader.

We next start the analysis of the dependence of various functions entering Theorem \ref{Thm-Main-Smooth} with respect to $n$:

\begin{lemma}[Convergence of $\gamma_n$]
	\label{lemma:convergence_gamma}
	With $a$ satisfying \eqref{Classical-ass-a}--\eqref{Additional-Ass-a-1} 
 and $(a_n)_{n \in \N}$ as in \eqref{Def-a-n}. 
 
 	Let $\gamma_0 >0$ and define the functions:
	\begin{equation}
		\label{Def-gamma-gamma-n}
		\gamma(x) = \gamma_0 + \int_0^x \frac{1}{a(\tilde x)}  \ud \tilde x,
		\quad
		\text{ and, for } n \in \N, \, 
		\gamma_n(x) = \gamma_0 + \int_0^x \frac{1}{a_n(\tilde x)}  \ud \tilde x, 
		 \quad x \in [0,L].
	\end{equation}
	Then 
	\begin{equation}
		\label{Unif-Conv-Gamma-n}
		\lim_{n \to \infty} \| \gamma_n- \gamma\|_{L^\infty(0,L)} = 0.
	\end{equation}
	Moreover, setting 
	$$
		\O_n = \{ (t,x) \in \R \times (0,L), \ |t| \leq \gamma_n(x)\}
	$$
	we have 
	\begin{equation}
		\label{Conv-O-n}
		1_{\O_n} \rightharpoonup 1_\O \text{ weakly-$\star$ in } L^\infty(\mathbb{R} \times (0,L)).
	\end{equation}
	In other words, for any function $g \in L^1(\mathbb{R} \times (0,L))$,
	\[
		\lim_{n \to \infty} \iint_{\O_n} g(t,x) \, \ud t \ud x
		= 
		\iint_{\O} g(t,x) \, \ud t \ud x. 
	\]
	Similarly, 
	\begin{equation}
		\label{Conv-gamma-n-L}
		1_{(-\gamma_n(L),\gamma_n(L))} \rightharpoonup 1_{(-\gamma(L), \gamma(L))}  \text{ weakly-$\star$ in } L^\infty(\mathbb{R}).
	\end{equation}
\end{lemma}

\begin{proof}
		We first check the uniform convergence of the sequence $(\gamma_n)_{n \in \N}$ to $\gamma$:
		\[
			\sup_{ x \in [0,L]} \{ |\gamma_n(x) - \gamma(x)| \}
			= 
			\sup_{ x \in [0,L]} \left| \int_0^x \left( \frac{1}{a_n(\tilde x)} - \frac{1}{a(\tilde x)} \right) \ud \tilde x \right| 
			\leq 
			\int_0^L \left| \frac{1}{a_n(\tilde x)} - \frac{1}{a(\tilde x)} \right| \ud \tilde x 
			\leq 
			\frac{1}{a_{\inf}^2} \| a_n - a \|_{L^1(0,L)}.
		\]
		The right-hand side tends to zero as $n \to \infty$ since the sequence $(a_n)_{n \in \N}$ strongly converges to $a$ in $L^1(0,L)$. We have thus proved \eqref{Unif-Conv-Gamma-n}.
		
		We now prove the $L^\infty(\R \times (0,L))$ weak-$\star$ convergence of $(1_{\O_n})_{n \in \N}$ to $1_\O$. For $g \in L^1(\R \times (0,L))$, $|1_{\O_n} g|$ is bounded by $|g|$, which is $L^1(\R \times (0,L))$, and $(t,x)$ almost everywhere, $((1_{\O_n} g)(t,x))_{n\in \N}$ converges to $(1_\O g)(t,x)$. We thus conclude by Lebesgue's dominated convergence theorem that 
		\[
			\lim_{n \to \infty} \iint_{\O_n} g(t,x) \,  \ud t\ud x = \iint_{\O} g(t,x) \,\ud t\ud x.
		\]
		Since $g$ is arbitrary in $L^1(\R \times (0,L))$, we have proved the convergence \eqref{Conv-O-n}. 
		
		The proof of the convergence \eqref{Conv-gamma-n-L} is similar and left to the reader.
\end{proof}

We also use the following Lemma: 
\begin{lemma}[Convergence of the sequence of weights]
	\label{Lem-Convergence-Weights}
	With $a$ satisfying \eqref{Classical-ass-a}--\eqref{Additional-Ass-a-1} 
 and $(a_n)_{n \in \N}$ be as in \eqref{Def-a-n}, define $\gamma_n$ as in \eqref{Def-gamma-gamma-n}. 
 
	 Choose the weight function $\varphi = \varphi_1$ given by \eqref{Def-varphi1} (respectively $\varphi = \varphi_\varepsilon$ given by \eqref{Def-varphiEps} for some $\varepsilon >0$, or $\varphi = \varphi_0$ given by \eqref{Def-varphi0}).
	 
	For each $n \in \N$, we denote the corresponding weight function $\varphi_n$ given by $\gamma$ replaced by $\gamma_n$ in the formula \eqref{Def-varphi1} (respectively \eqref{Def-varphiEps}, or \eqref{Def-varphi0}). 
	
	Then 
	\begin{equation}
		\label{Conv-Weights}
		\lim_{n \to \infty} \| \varphi_n - \varphi \|_{L^\infty(\R \times (0,L)} = 0, 
        \quad \text{ and } \quad \sup_{n \in \N} \|\varphi_n\|_{W^{1,\infty}(\O_{n})} < \infty.
	\end{equation}
\end{lemma}
\begin{remark}
	\label{Remark-weights-phi-2}
	Note that the choices of weight functions given by \eqref{Def-varphi2} and \eqref{Def-varphi20} are not discussed in Lemma \ref{Lem-Convergence-Weights}, since with these choices, the corresponding weight functions are independent of $n \in \N$. 
\end{remark}
\begin{proof}
	The proof is straightforward in view of the convergence property \eqref{Unif-Conv-Gamma-n}.
\end{proof}

Finally, we recall the following result from the companion article, that we specify to the $1$d case:
\begin{theorem}[\cite{EIMO-2026-I}]
	\label{Thm-Regularization}
	Let $T>0$ and $L>0$.
	
	Let $a \in L^\infty(0,L)$ and a sequence $(a_n)_{n \in \N} \in L^\infty(0,L)$ such that, for some $a_{\inf} >0$ and $a_{\sup}$,
	\begin{align}
		\label{Ass-WP-a}
		&
		a_{\inf} \leq a(x) \leq a_{\sup} \text{ in } (0,L), 
		\\
		\label{Ass-WP-a-n}
		&
		\forall n \in \N,\, a_{\inf} \leq a_n(x) \leq a_{\sup} \text{ in } (0,L),  
		\\
		\label{Convergence-a-n-a}
		& (a_n) \underset{n \to \infty} \longrightarrow a \text{ in } L^1(0,L), 
		\hbox{ and } 
		a_n \underset{n \to \infty} \longrightarrow a \text{ almost everywhere in } (0,L). 
	\end{align}
	Then, for any $(y_0, y_1) \in H^1_0(0,L) \times L^2(0,L)$, denoting by $y$ and $y_n$ the solutions of 
	\begin{equation}
		\label{Wave-eq-a}
		\left\{
			\begin{array}{ll}
				\partial_{tt} y - \partial_x (a^2 \partial_x y) = 0 & \text{ in } (0,T) \times (0,L), 
				\\
				y (t,0) = y(t,L) = 0 & \text{ in } (0,T), 
				\\ 
				(y, \partial_t y)\Big|_{t= 0} = (y_0, y_1) & \text{ in } (0,L),
			\end{array}
		\right.
	\end{equation}
	and
	\begin{equation}
		\label{Wave-eq-a-n}
		\left\{
			\begin{array}{ll}
				\partial_{tt} y_n - \partial_x(a_n^2 \partial_ x y_n) = 0 & \text{ in } (0,T) \times (0,L), 
				\\
				y_n (t,0) = y_n(t,L) = 0 & \text{ in } (0,T), 
				\\ 
				(y_n, \partial_t y_n)\Big|_{t= 0} = (y_0, y_1) & \text{ in } (0,L),
			\end{array}
		\right.
	\end{equation}
	the sequence $(y_n)_{n \in \N}$ converges strongly to $y$ in $L^2(0,T; H^1_0(0,L)) \cap H^1(0,T; L^2(0,L))$ as $n \to \infty$, and the sequence $(y_n(T), \partial_t y_n(T))_{n \in \N}$ converges strongly to $(y(T), \partial_t y(T))$ in $H^1_0(0,L)\times L^2(0,L)$.
\end{theorem}

As a corollary, we have the following result:
\begin{corollary}
	\label{Cor-with-a-source-term}
	Under the same assumptions as Theorem \ref{Thm-Regularization}, for any $(y_0, y_1) \in H^1_0(0,L) \times L^2(0,L)$ and $f \in L^1(0,T; L^2(0,L))$, denoting by $y$ and $y_n$ the solutions of 
	\begin{equation}
		\label{Wave-eq-a-with-f}
		\left\{
			\begin{array}{ll}
				\partial_{tt} y - \partial_x (a^2 \partial_x y) = f & \text{ in } (0,T) \times (0,L), 
				\\
				y (t,0) = y(t,L) = 0 & \text{ in } (0,T), 
				\\ 
				(y, \partial_t y)\Big|_{t= 0} = (y_0, y_1) & \text{ in } (0,L),
			\end{array}
		\right.
	\end{equation}
	and
	\begin{equation}
		\label{Wave-eq-a-n-with-f}
		\left\{
			\begin{array}{ll}
				\partial_{tt} y_n - \partial_x(a_n^2 \partial_x y_n) = f & \text{ in } (0,T) \times (0,L), 
				\\
				y_n (t,0) = y_n(t,L) = 0 & \text{ in } (0,T), 
				\\ 
				(y_n, \partial_t y_n)\Big|_{t= 0} = (y_0, y_1) & \text{ in } (0,L),
			\end{array}
		\right.
	\end{equation}
	the sequence $(y_n)_{n \in \N}$ converges strongly to $y$ in $L^2(0,T; H^1_0(0,L)) \cap H^1(0,T; L^2(0,L))$ as $n \to \infty$, and the sequence $(y_n(T), \partial_t y_n(T))_{n \in \N}$ converges strongly to $(y(T), \partial_t y(T))$ in $H^1_0(0,L)\times L^2(0,L)$.
\end{corollary}

\begin{proof}[Sketch of the proof]
	We only provide a sketch of the proof as it comes from classical arguments in semigroup theory.
	
	Write $(\T(t))_{t \in \R}$ the group of isometry spanned by the wave equation on $H^1_0(0,L) \times L^2(0,L)$ with speed $a$, and for all $n \in \N$, $(\T_{n}(t))_{t \in \R}$ the group of isometry spanned by the wave equation on $H^1_0(0,L) \times L^2(0,L)$ with speed $a_n$. Theorem \ref{Thm-Regularization} implies that for any $Y_0 \in H^1_0(0,L) \times L^2(0,L)$, 
	\begin{equation}
		\label{Previous-Conv-Result}
		\lim_{n \to \infty}\left(  \| \T_n(t) Y_0 - \T(t) Y_0\|_{L^2(0,T; H^1_0(0,L)\times L^2(0,L))}  +   \| \T_n(T) Y_0 - \T(T) Y_0\|_{H^1_0(0,L)\times L^2(0,L)}\right) = 0.
	\end{equation}
	Now, for $f \in L^1(0,T; L^2(0,L))$, we set
	$$
		F(t) = \left( \begin{array}{c} 0 \\ f(t)\end{array}\right), \quad t \in (0,T).
	$$
	With $y$ and $y_n$ the respective solutions of  \eqref{Wave-eq-a-with-f} and  \eqref{Wave-eq-a-n-with-f}, we introduce 
	$$
		Y_0 =  \left( \begin{array}{c} y_0 \\ y_1 \end{array}\right), 
		\quad
		Y(t) = \left( \begin{array}{c} y(t) \\ \partial_t y(t)\end{array}\right), 
		\quad
		Y_n(t) = \left( \begin{array}{c} y_n(t) \\ \partial_t y_n(t)\end{array}\right), 
		\quad t \in (0,T).
	$$
	We have, for all $t \in [0,T]$,
	$$
		Y(t) = \T(t) Y_0 + \int_0^t \T(t-s) F(s) \, \ud s, 
		\quad 
		Y_n(t) = \T_n(t) Y_0 + \int_0^t \T_n(t-s) F(s) \, \ud s,
	$$
	and thus 
	\begin{multline*}
		\|Y_n(t) - Y(t)\|_{H^1_0(0,L)\times L^2(0,L)} 
		\\
		\leq 
		\|  \T_n(t) Y_0 - \T(t) Y_0\|_{H^1_0(0,L)\times L^2(0,L)}
		+ 
		\int_0^t \|(\T_n (t-s) - \T(t-s))F(s) \|_{H^1_0(0,L)\times L^2(0,L)} \, \ud s.
	\end{multline*}
	Using then that for all $(t,s) \in [0,T]^2$,
	$$
		\|(\T_n (t-s) - \T(t-s))F(s) \|_{H^1_0(0,L)\times L^2(0,L)}\leq 2 \| f(s)\|_{L^2(0,L)}, 
	$$
	and the convergence \eqref{Previous-Conv-Result}, we conclude by Lebesgue's dominated convergence theorem that 
	$$
		\lim_{n \to \infty}\left(  \| Y_n - Y \|_{L^2(0,T; H^1_0(0,L)\times L^2(0,L))}  +   \| Y_n(T) - Y(T)\|_{H^1_0(0,L)\times L^2(0,L)}\right) = 0, 
	$$ 
	which coincides with the statement of Corollary \ref{Cor-with-a-source-term}.
\end{proof}

We give the following result of hidden regularity of the normal derivative 
in the case of {\BV} velocities. The proof can be obtained by using sidewise energy estimates as they are used in \cite{fernandez2002null}.

\begin{lemma}[Hidden regularity for $a \in \BV$ and weak convergence of the normal traces]\label{lemma-hidden-regularity}
Given $a$ satisfying  \ref{Classical-ass-a}--
\ref{Additional-Ass-a-1},  initial conditions  $(y_0, y_1) \in H_0^1(0,L)\times L^2(0,L)$ and right hand side 
$f \in L^1(0,T;L^2(0,L))$,  the solution of \eqref{Wave-eq-a-with-f} satisfies
\[
\partial_x y(\cdot,L) \in L^2(0,T).
\] 
Moreover, if $(a_n)_{n \in \N}$ is as in \eqref{Def-a-n}, the normal traces $(\partial_x y_n(\cdot,L))_{n \in \N}$, corresponding to the solutions $y_n$ of \eqref{Wave-eq-a-n-with-f}, weakly converge to $\partial_x y(\cdot, L)$ in $L^2(0,T)$. 
\end{lemma}

\begin{proof}
There are two main steps in the proof: first, we establish a uniform bound on the 
sequence of normal traces $(\partial_x y_n(\cdot, L))_{n \in \N}$ in $L^2(0,T)$ by means 
of a reverse sidewise energy estimate; and secondly, by 
identifying the weak limit of the sequence. 

First we prove uniform bound of the normal traces for smooth data, with $T > 0$,  $(y_0, y_1) \in H^2 \cap H^1_0(0,L) \times H^1_0(0,L)$ and $f \in H^1((0,T)\times (0,L))$. 
Let $n \in \mathbb{N}$. By classical energy conservation, we have, for some $C$ independent of $n$, and $t \in [0,T]$,
\begin{multline}
	\label{energy-conservation-extended}
    E_n(t) := 
	\|\partial_t y_n(t)\|_{L^2(0,L)}^2 + \|a_n \partial_x y_n(t)\|_{L^2(0,L)}^2 
    \leq C M_0^2, 
    \\\text{where we set } M_0 =  \|y_0\|_{H^1_0(0,L)} + \|y_1\|_{L^2(0,L)} 
    +\|f\|_{L^1(0,T; L^2(0,L))}, 
\end{multline}
where $y_n$ is the corresponding solution of \eqref{Wave-eq-a-n-with-f}.

For each  $x \in [0,L]$, we define the sidewise energy:
\begin{equation}
	\label{Def-Gn}
	G_n(x) = \int_{0}^{{T}}  \left( |\partial_t y_n(t,x)|^2 + a_n^2(x) |\partial_x y_n(t,x)|^2 \right) \ud t.
\end{equation}

Taking into account that $a_n$ is and the data are smooth, the solutions $y_n$ are smooth, and we have 
\begin{align}
	\label{dG-dx-1}
	\frac{\ud }{\ud x} G_n(x) ={}& 
    \int_{0} ^{ T } \left( 2 \partial_t y_n \partial_{tx} y_n + 2 a_n^2 \partial_x y_n \partial_{xx} y_n + \partial_x (a_n^2) |\partial_x y_n|^2  \right) \ud t.
\end{align}
Integrating by parts with respect to $t$ the term 
\begin{equation} \label{Gippt1}
    	\int_{0}^{T} \partial_t y_n\,\partial_{tx} y_n\,\ud t 
	= -\int_{0}^{T} \partial_{tt} y_n\,\partial_{x} y_n\,\ud t
    +\partial_t y_n \,\partial_x y_n \Big|_{0}^{T}
\end{equation}
and using the equation $\partial_{tt} y_n = \partial_x(a_n^2 \partial_x y_n) +f= a_n^2 \partial_{xx} y_n + \partial_x(a_n^2) \partial_x y_n +f$, we obtain 
from \eqref{dG-dx-1} and \eqref{Gippt1} that 
\begin{equation}
	\label{dG-dx-2}
	\frac{\ud }{\ud x} G_n(x) 
    =  2 \partial_t y_n \partial_x y_n \Big|_{0}^{T} -  \int_{0}^{T}   \partial_x(a_n^2) |\partial_x y_n|^2 \, \ud t
    -2\,\int_0^T f\partial_x y_n\,\ud t,
\end{equation}
and then
\begin{align}
	\label{dG-dx-abs}
	\frac{\ud }{\ud x} G_n(x) 
&\leq   2 \left| \partial_t y_n \partial_x y_n \Big|_{0}^{T} \right| 
+  2 \left|\partial_x \log a_n \right| G_n(x)+2\left|\,\int_0^T f\partial_x y_n\,\ud t\right|.
\end{align}

In order to get a bound for the first term in the right-hand side of
\eqref{dG-dx-abs}, we notice that, for every $x \in [0,L]$ and any
$t \in [0,T]$, we have
\[
|2 \partial_t y_n  \partial_x y_n | \leq \frac{1}{a_n(x)} \left( |\partial_t y_n |^2 + a_n^2(x) |\partial_x y_n |^2 \right) \leq \frac{1}{a_{\inf}} \left( |\partial_t y_n |^2 + a_n^2(x) |\partial_x y_n |^2 \right), 
\]
and hence from \eqref{energy-conservation-extended} 
\begin{equation}\label{bound_xt1}
2\int_0^L \left| \partial_t y_n \partial_x y_n \Big|_{0}^{T} \right| \ud x \leq \dfrac{2}{a_{\inf}} M_0^2.
\end{equation} 

Similarly, to get a bound on the last term in the right-hand side of
\eqref{dG-dx-abs}, we simply remark, using \eqref{energy-conservation-extended}, that 
\begin{equation}
    \label{bound_xt3}
    \int_0^L \left|\,\int_0^T f\partial_x y_n\,\ud t\right| \ud x
    \leq 
    \|f\|_{L^1(0,T; L^2(0,L))} \| \partial_x y_n\|_{L^\infty(0,T;L^2(0,L))}
    \leq 
    \frac{C}{a_{\inf}^2} M_0^2.
\end{equation}

 For each $x \in [0,L]$ and $y \in [0,x]$, from \eqref{dG-dx-abs}, 
  \eqref{bound_xt1}--\eqref{bound_xt3} and Gronwall 
 inequality in $[y,x]$ we get
\begin{equation}
	\label{G-Gronw}
	G_n(x) \leq  \exp\left( 2 \int_0^L   |\partial_x \log a_n(x)|  \ud x \right)  \left( G_n(y) + \left(\dfrac{2}{a_{\inf}} +\frac{C}{a_{\inf}^2}\right) M_0^2 \right).
\end{equation}

From Proposition \eqref{Prop-a-n-and-a} 
we have, for
each $n\in \N$,
\[
\int_0^L |\partial_x \log a_n| \, \ud x \leq 
\frac{1}{a_{\inf}} \| a_n \|_{\BV(0,L)} 
\leq 
\frac{1}{a_{\inf}} \| a \|_{\BV(0,L)} 
< \infty.
\]
Therefore,  for all $x \in [0,L]$ and $y \in [0,x]$, with \eqref{energy-conservation-extended} we get
\begin{equation}
	\label{G-Gronw2}
	G_n(x) \leq  M\left( G_n(y) + \left(\dfrac{2}{a_{\inf}} +\frac{C}{a_{\inf}^2}\right) M_0^2 \right),\quad 
    M:= \exp\left(\frac{2\|a\|_{\BV(0,L)}}{a_{\inf}}\right).
\end{equation}
Integrating \eqref{G-Gronw2}  in $ (0, x) $  with respect to $y$ and
using  \eqref{energy-conservation-extended}, we get,
from
for all $x\in[0,L]$,
\begin{equation}
\label{G-Gronw3}
	G_n(x) \leq  M  \left( \dfrac 1x \int_0^L G_n(y) dy + L \left(\dfrac{2}{a_{\inf}} +\frac{C}{a_{\inf}^2}\right) M_0^2 \right) \leq
     M \left(\dfrac{CT}{x}+ \dfrac{2L}{a_{\inf}} +\frac{CL}{a_{\inf}^2}\right)M_0^2.
\end{equation} 
From the fact that
\begin{equation}\label{GL}
\int_0^T |\partial_x y_n(t,L)|^2 \, \ud t\leq \frac{1}{a_{\inf}^2}\int_0^T a_n^2(L) |\partial_x y(t,L)|^2 \, \ud t \le \frac{1}{a_{\inf}^2} G_n(L)
\end{equation}
and \eqref{G-Gronw3} evaluated at  $x=L$ we conclude
that the   traces are uniformly bounded in $L^2(0,T)$:
\begin{multline}
	\label{Uniform-Trace-Bound}
	    \| \partial_x y_n(\cdot, L) \|_{L^2(0,T)}^2 
        \\
        \leq 
         \frac{1}{a_{\inf}^2}\exp\left(\frac{2\|a\|_{\BV(0,L)}}{a_{\inf}}\right) \left(\dfrac{CT}{L}+ \dfrac{2L}{a_{\inf}} +\frac{CL}{a_{\inf}^2}\right)
         \left(\|y_0\|_{H^1_0(0,L)} + \|y_1\|_{L^2(0,L)} 
    +\|f\|_{L^1(0,T; L^2(0,L))}\right)^2.
\end{multline}

By density of smooth data $(y_0, y_1, f)$ in $H^1_0(0,L)\times L^2(0,L)\times L^1(0,T;L^2(0,L))$, the estimate \eqref{Uniform-Trace-Bound} actually holds for any solution $y_n$ of \eqref{Wave-eq-a-n-with-f} with  data $(y_0, y_1, f)$ in $H^1_0(0,L)\times L^2(0,L)\times L^1(0,T;L^2(0,L))$.

Accordingly, for any  $(y_0, y_1, f)$ in $H^1_0(0,L)\times L^2(0,L)\times L^1(0,T;L^2(0,L))$, the solutions $y_n$ of \eqref{Wave-eq-a-n-with-f} satisfy 
\begin{equation}
	\label{Uniform-Trace-Bound-bis}
	    \sup_{n \in \N} \| \partial_x y_n(\cdot, L) \|_{L^2(0,T)}^2 <\infty.
\end{equation}

%
From \eqref{Uniform-Trace-Bound-bis}, there exists a subsequence (still indexed by $n$) that  converges  weakly to some limit $\mu \in L^2(0,T)$:
\begin{equation}
	\label{weak-conv-trace-sub}
	\partial_x y_n(\cdot, L) \rightharpoonup \mu \quad \text{weakly in } L^2(0,T).
\end{equation}

In order to identify $\mu$ with $\partial_x y(\cdot, L)$, we follow  the strategy of \cite{EIMO-2026-I}:
Recall the weak formulation of the normal trace $\partial_x y(\cdot, L)$ introduced in \cite[Definition~2.4]{EIMO-2026-I} as the unique element of $(H^{1/2}(0,T))'$ such that for all   $\varphi \in H^1(0,T; L^2(0,L)) \cap L^2(0,T; H^1(0,L))$: 
\begin{multline*}
	\label{Def-Weak-Trace-1d}
	\langle a^2(L) \partial_x y(\cdot, L), \, \varphi(\cdot, L) \rangle_{(H^{1/2}(0,T))', H^{1/2}(0,T)} 
	= \int_{0}^L \partial_t y(t, \cdot) \varphi(t, \cdot) \ud x \Big|_{t=0}^{t=T} 
	- \int_{0}^{T}\int_0^L \partial_t y \partial_t \varphi \, \ud x \ud t 
	\\ 
    + \int_{0}^{T}\int_0^L a^2 \partial_x y \partial_x \varphi \, \ud x \ud t
    - \int_{0}^{T}\int_0^L f  \varphi \, \ud x \ud t.
\end{multline*}
Applying this definition to $y_n$ and using the strong convergence of $(\partial_t y_n)_{n \in \N}$ to $\partial_t y$, of $(\partial_x y_n)_{n \in \N}$ to $\partial_x y$ in $L^2((0,T)\times(0,L))$ and of $(\partial_t y_n(T))$ to $\partial_t y(T)$ in $L^2(0,L)$, from Corollary~\ref{Cor-with-a-source-term}, together with the weak-$\star$ $L^\infty(0,L)$ convergence of $a_n^2$ to $a^2$ and $a_n(L) \to a(L^-) > 0$, we deduce that $\partial_x y_n(\cdot, L)$ converges to $\partial_x y(\cdot, L)$ in $(H^{1/2}(0,T))'$. It follows that the weak limit $\mu$ coincides with $\partial_x y(\cdot, L)$, implying in particular $\partial_x y(\cdot, L) \in L^2(0,T)$.
\end{proof}

We also need the following result, for which we did not find any proof at this level of regularity.  This is the result for which we require $a$ to be in $W^{1,1}$ in a neighborhood of $x = L$.

\begin{lemma}[Strong convergence of the normal traces]
	\label{Lemma-Conv-Normal-Trace} 
	With the same notations as in Theorem \ref{Thm-Regularization}, $a$ satisfying \eqref{Classical-ass-a}--\eqref{Additional-Ass-a-1}--\eqref{Add-Reg-Ass-Close-to-L}
 and $(a_n)_{n \in \N}$ be as in \eqref{Def-a-n}, the normal traces $(\partial_x y_n(\cdot,L))_{n \in \N}$ strongly converge to $\partial_x y(\cdot, L)$ in $L^2(0,T)$. 
\end{lemma}

\begin{proof}
In order to obtain strong convergence in $L^2(0,T)$, we use
the assumption  $a\in W^{1,1}(I_\delta)$ with $I_\delta := (L-\delta,L)$ and  $\delta>0$, which  implies (recall Proposition \ref{Prop-a-n-and-a}) that 
\begin{equation}\label{Conv_a}
    a_n \to a \, \text{ in } \, W^{1,1}(I_\delta).    
\end{equation}
Identity \eqref{dG-dx-2}  can be rewritten as
\begin{equation} \label{dGnEq}
    \dfrac{d}{dx}G_n(x)  = \partial_t y_n(T,x) \partial_x y_n(T,x)- y_1(x) \partial_x y_0(x) - 2 \dfrac{\partial_x a_n}{a_n} G_{n,2}(x)
    -2\,\int_0^T f\partial_x y_n\,\ud t,
    \end{equation}
where  
$$ G_{n,2} (x) := \frac{1}{2} \int_0^T a_n^2(x) |\partial_x y_n(t,x)|^2 \ dt.$$

We will show that  each term at the right-hand side  of \eqref{dGnEq} can pass to the limit in $L^1(I_\delta)$. 
Indeed, from Theorem \ref{Thm-Regularization} we have that 
 $ \partial_x y_n  \to \partial_x y $
 in $L^2(0,T;L^2(0,L))$, and then
\[\int_0^T f\partial_x y_n\,\ud t \to \int_0^T f\partial_x y\,\ud t\]
in $L^1(0,L)$.
Also from Theorem \ref{Thm-Regularization} we have that  $ \partial_t y_n(T,\cdot) \to \partial_t y(T,\cdot )$
and 
$ \partial_x y_n(T,\cdot) \to \partial_x y(T,\cdot )$ in $L^2(0,L)$. From this we obtain that
\begin{equation}
    \partial_t y_n(T,\cdot) \partial_x y_n(T,\cdot) \to \partial_t y(T,\cdot) \partial_x y(T,\cdot) \quad \text{in} \,\, L^1(0,L).
\end{equation}

Now, on one hand, from Corollary \ref{Cor-with-a-source-term}, $y_n \to y$ in $L^2(0,T; H^1_0(0,L)) \cap H^1(0,T; L^2(0,L))$ and thus 
\begin{equation}
    G_{n}  \to G \quad \text{and} \quad  G_{n,2}   \to G_{2} \quad \text{in} \, \, L^1(0,L).
\end{equation}
where
\begin{equation}
G(x)  := \frac{1}{2} \int_0^T \left( |\partial_t y(t,x)|^2  + a^2 |\partial_x y(t,x)|^2 \right)\ dt \quad 
\text{and} \quad 
    G_{2} (x) := \frac{1}{2} \int_0^T a^2 |\partial_x y(t,x)|^2 \ dt. 
\end{equation}

On the other hand, from \eqref{G-Gronw3}  we have that, for each $x \in I_\delta$, 
\begin{equation}
\label{Gn-Gronw4}
G_{n,2}(x) \leq	G_n(x) \leq  
     M  \left( \dfrac {CT}{L-\delta} + \dfrac{2L}{a_{\inf}} + \dfrac{CL}{a_{\inf}^2} \right) M_0^2.
\end{equation} 
Accordingly, $(G_{n,2})_{n \in \N}$ is weakly-$\star$ convergent to $G_2$ in $L^\infty(I_\delta)$.

Since, from \eqref{Conv_a} we have that $\partial_x a_n \to \partial_x a$ in $L^1(I_\delta)$ and $\forall n \in \N, \ a_n \geq a_{\inf}>0$,  we deduce that 
\[  \dfrac{\partial_x a_n}{a_n} G_{n,2} \to \dfrac{\partial_x a}{a} G_{2} \,\, \text{in} \,\, L^1(I_\delta).  \]

Therefore, we conclude that $G_n \to G$ in $W^{1,1}(I_\delta)$, and in particular $G_n(L) \to G(L)$. In other words, we have the convergence $\|a_n(L) \partial_x y_n(\cdot,L)\|_{L^2(0,T)} \to   \|a(L) \partial_x y_n(\cdot,L)\|_{L^2(0,T)}$. Since $(a_n)$ converges to $a$ in $W^{1,1}(I_\delta)$, the sequence $(a_n(L))$ converges to $a(L)$, and thus, by Lemma \ref{lemma-hidden-regularity}, the sequence $(a_n(L) \partial_x y_n(\cdot,L))$ weakly converges to $a(L) \partial_x y(\cdot,L)$ in $L^2(0,T)$. The convergence of the norms thus implies that $(a_n(L) \partial_x y_n(\cdot,L))$ strongly converges to $a(L) \partial_x y(\cdot,L)$ in $L^2(0,T)$, implying in particular, in view of the convergence $a_n(L)\to a(L)$ and $a(L) \geq a_{\textrm{inf}} $ that 
\[
\partial_x y_n(\cdot,L)\longrightarrow
\partial_x y(\cdot,L)
\qquad\text{strongly in }L^2(0,T).
\]
This concludes the proof of Lemma \ref{Lemma-Conv-Normal-Trace}. 
\end{proof}

We are now in position to prove Theorem \ref{Thm-Main}. 

\begin{proof}[Proof of Theorem \ref{Thm-Main}]
	For $a \in \BV(0,L)$ satisfying \eqref{Classical-ass-a}--\eqref{Additional-Ass-a-1}--\eqref{Add-Reg-Ass-Close-to-L}, we first extend it on $\R$ as in \eqref{a-extension}, and introduce the sequence $(a_n)_{n \in \N}$ given by \eqref{Def-a-n}. 
	
	We choose $\varphi$ as being one of the weights $\varphi_{1}$, $\varphi_\varepsilon$, $\varphi_0$, $\varphi_{2, \varepsilon}$, $\varphi_{2,0}$ (recall their definitions in \eqref{Def-varphi1}, \eqref{Def-varphiEps}, \eqref{Def-varphi0},  \eqref{Def-varphi2},  \eqref{Def-varphi20}), and we call $\varphi_n$ the corresponding choice with velocity $a_n$. 
	
	Let $(y_0,y_1) \in H^1_0(0,L)\times L^2(0,L)$ and $f \in L^2(\O_\gamma)$. We extend $f$ in $\R \times (0,L)$ by $0$ outside $\O_\gamma$, and we still denote its extension by $f$. We define then $y$ and $y_n$ as the respective solutions of  \eqref{Wave-eq-a-with-f} and \eqref{Wave-eq-a-n-with-f}. 
	
	Applying the Carleman estimates obtained in Theorem \ref{Thm-Main-Smooth}, we have 
	\begin{multline}
		\label{Carleman-for-smooth-n}
		\iint_{(t,x) \in \O_n} e^{2s\varphi_n} \left( s^2 \left|\partial_t y_n \right|^2 +s^2 a_n(x)^2\left|\partial_x y_n \right|^2 + s^4\left| y_n\right|^2    \right) \ud t \ud x 
		\\
		\leq 
		C_a	\iint_{(t,x) \in \O_n} e^{2s\varphi_n} \left| f \right|^2 \ud t \ud x 
		+ C_a s \int_{t \in (- \gamma_n(L),\gamma_n(L))} e^{2s\varphi_n(t,L)} \left| \partial_x y_n (t,L)\right|^2 \ud t. 
	\end{multline}
	where, according to Proposition \ref{Prop-a-n-and-a}, the constant $C_a$ can be taken independently of $n$ and of the form \eqref{Dependence-C-a}.
	
	We can then pass to the limit in \eqref{Carleman-for-smooth-n} as $n\to \infty$: in view of the convergences \eqref{Unif-Conv-Gamma-n}, \eqref{Conv-gamma-n-L}, \eqref{Conv-Weights}, Corollary \ref{Cor-with-a-source-term} and Lemma \ref{Lemma-Conv-Normal-Trace}  (here, we use the assumption \eqref{Add-Reg-Ass-Close-to-L}), we get the estimate \eqref{Full-Carleman} with a constant $K_a$ of the form \eqref{Dependence-K-a}.

 	The estimate  \eqref{Carleman-est-at-t=0-a-BV}  can be proven similarly, 
    since the constants $C_{a_n,0}$ in the application of the Carleman estimate
    \eqref{Carleman-est-at-t=0} are uniform for the velocity $a_n$.
  
    Details are left to the reader.
\end{proof}

\section{Lipschitz stability of the inverse problem: Proof of Theorem \ref{Thm-Lipschitz-stability}}
\label{Sec-Inv-Pbs}

Given $p, p^* \in L^2(0,L)$, and denoting by $v$ and $v^*$ the respective solutions of \eqref{problem:original:1d},  we introduce the variable
\[
	y = \partial_t (v - v^*),
\]
which satisfies
\begin{align*}
	\begin{cases}
		\partial_{tt}y -\partial_x(a^2 \partial_x y) +p y =(p^*-p) \partial_t v^* ,&(t,x)\in  (0,T)\times (0,L),
		\\
		y(t,0)=0, \ y(t,L)=0,& t\in (0,T),
		\\
		y(0,x)=0,\quad \partial_t y(0,x)=(p^*-p) v_0,& x\in (0,L).
	\end{cases}
\end{align*}

We then extend (in time) the functions $y$ and $\partial_t v^{*}$ to $(-T,T)$ by taking their odd extensions in the $t$-variable, still denoted the same for simplicity. This odd extension enables us to guarantee that the extended function $\partial_t v^*$, belongs to  $L^2(-T,T;L^\infty(0,L))$. 

The extended function then satisfies:
\begin{align*}
	\begin{cases}
		\partial_{tt}y -\partial_x(a^2 \partial_x y) +p y =(p^*-p) \partial_t v^* ,&(t,x)\in  (-T,T)\times (0,L),
		\\
		y(t,0)=0, \ y(t,L)=0,& t\in (-T,T),
		\\
		y(0,x)=0,\quad \partial_t y(0,x)=(p^*-p) v_0,& x\in (0,L).
	\end{cases}
\end{align*}
and 
$$
	\partial_x y(t, L) = - \partial_x y(-t, L) \quad \text{ in } (-T,T).
$$
We then apply Theorem \ref{Thm-Main} with the weight function $\varphi = \varphi_{2,0}$ in \eqref{Def-varphi20}, and we choose $\gamma_0 >0$ such that 
$$
	\gamma_0 + \int_0^L \frac{1}{a(x)} \, \ud x < T.
$$
Then, applying Theorem \ref{Thm-Main}, we get, for all $s \geq 1$: 
\begin{multline}
	\label{Full-Carleman-InvPb}
		s \int_0^L e^{2 s \varphi(0, x)} |\partial_t y(0,x)|^2  \, \ud x 
		+
		\iint_{(t,x) \in \O_\gamma} e^{2s\varphi} \left( s^2 \left|\partial_t y \right|^2 +s^2 a(x)^2\left|\partial_x y \right|^2 + s^4\left| y\right|^2    \right) \ud t \ud x 
		\\
		\leq 
		K	\iint_{(t,x) \in \O_\gamma} e^{2s\varphi} \left| p y \right|^2 \ud t \ud x 
		+ 
		K	\iint_{(t,x) \in \O_\gamma} e^{2s\varphi} \left| (p-p^*) \partial_t v^* \right|^2 \ud t \ud x 
		\\
		+ 
		K s \int_{(t,L) \in \partial \O_\gamma} e^{2s\varphi(t,L)} \left| \partial_x y (t,L)\right|^2 \ud t. 
\end{multline}
Let us now focus on the terms in the right hand side of \eqref{Full-Carleman-InvPb}
$$
	\| p y e^{s \varphi}\|_{L^2(\O_\gamma)}
	\leq
	C \| p \|_{L^2(0,L)} \| 1_{\O_\gamma} ye^{s\varphi} \|_{L^2(-T,T; L^\infty(0,L))}
$$

On the other hand, using that for all $x_0 \in [0,L)$, for all $z \in H^1(x_0,L)$ with $z(L) = 0$, we have $\| z\|_{L^\infty(x_0, L)}^2 \leq 2 \| z \|_{L^2(x_0, L)} \| z\|_{H^1(x_0, L)}$,   there exists a constant $C$ such that for all $s \geq 1$,
\begin{multline*}
	s^{3} \| 1_{\O_\gamma} y e^{s \varphi}\|_{L^2(-T,T; L^\infty(0,L))}^2
	\leq 
	2
	(s^2 \| 1_{\O_\gamma} y e^{s \varphi}\|_{L^2(-T,T; L^2(0,L))})
	(s \| 1_{\O_\gamma} y e^{s \varphi}\|_{L^2(-T,T; H^1(0,L))} )
	\\
	\leq 
	  C \text{ Left hand side of \eqref{Full-Carleman-InvPb}}
\end{multline*}
Therefore, the estimate \eqref{Full-Carleman-InvPb} yields: there exists $C>0$ such that for all $s \geq 1$, 
\begin{multline*}
		s \int_0^L e^{2 s \varphi(0, x)} |\partial_t y(0,x)|^2  \, \ud x 
		+
		s^3 \| 1_{\O_\gamma} y e^{s \varphi}\|_{L^2(-T,T; L^\infty(0,L))}^2
		\\
		\leq 
		C	\| p \|_{L^2(0,L)}^2  \| 1_{\O_\gamma} y e^{s \varphi}\|_{L^2(-T,T; L^\infty(0,L))}^2
		+ 
		C	\iint_{(t,x) \in \O_\gamma} e^{2s\varphi} \left| (p-p^*) \partial_t v^* \right|^2 \ud t \ud x 
		\\
		+ 
		C s \int_{(t,L) \in \partial \O_\gamma} e^{2s\varphi(t,L)} \left| \partial_x y (t,L)\right|^2 \ud t. 
\end{multline*}
We now fix $m >0$ such that $m > \| p^*\|_{L^2(0,L)}$ and we assume that  $\|p\|_{L^2(0,L)} \leq m$. 
The previous estimate implies that for all $s \geq s_0(m)$ (with $s_0(m) = 
C m^{2/3}$ for some constant $C$ large enough), 
\begin{multline*}
		s \int_0^L e^{2 s \varphi(0, x)} |\partial_t y(0,x)|^2\, \ud x 
		\\
		\leq 
		C	\iint_{(t,x) \in \O_\gamma} e^{2s\varphi} \left| (p-p^*) \partial_t v^* \right|^2 \ud t \ud x 
		+ 
		C s \int_{(t,L) \in \partial \O_\gamma} e^{2s\varphi(t,L)} \left| \partial_x y (t,L)\right|^2 \ud t. 
\end{multline*}
Replacing $\partial_t y(0, \cdot)$ by its value, we get
\begin{multline}
	\label{Full-Carleman-InvPb-2}
		s \int_0^L e^{2 s \varphi(0, x)} |p-p^*|^2  |v_0|^2 \, \ud x 
		\\
		\leq 
		C	\iint_{(t,x) \in \O_\gamma} e^{2s\varphi} \left| (p-p^*) \partial_t v^* \right|^2 \ud t \ud x 
		+ 
		C s \int_{(t,L) \in \partial \O_\gamma} e^{2s\varphi(t,L)} \left| \partial_x y (t,L)\right|^2 \ud t. 
\end{multline}
Now, from the condition \eqref{Non-vanishing-Cond} and the form of the weight function $\varphi = \varphi_{20}$ as in \eqref{Def-varphi20}, we get 
$$
	s \int_0^L e^{2 s \varphi(0, x)} |p-p^*|^2  |v_0|^2 \, \ud x 
	\geq 
	s \delta^2 \int_0^L e^{2 s x} |p-p^*|^2  \, \ud x 
$$
while 
\begin{align*}
	\iint_{(t,x) \in \O_\gamma} e^{2s\varphi} \left| (p-p^*) \partial_t v^* \right|^2 \ud t \ud x 
	&
	\leq 
	\int_{-L}^L e^{2 s x}  |p - p^*|^2 
		\left(\int_{-T}^{T} |\partial_t v^*|^2 e^{ - 2 s \beta a_{\inf} |t|} \, \ud t \right)
	\ud x
	\\ 
	&
	\leq 
	\frac{1}{s \beta a_{\inf} } \| \partial_t v^*\|_{L^2(0,T; L^\infty(0,L))}^2
	\int_{-L}^L e^{2 s x}  |p - p^*|^2	\ud x.	
\end{align*}
Hence, for all $s \geq s_0(m)$,
$$
	\left( s \delta^2 - \frac{1}{s \beta a_{\inf} }  \| \partial_t v^*\|_{L^2(0,T; L^\infty(0,L))}^2\right) 
	\int_{-L}^L e^{2 s x}  |p - p^*|^2	\ud x
	\leq 
	C s \int_{-\gamma(L)}^{\gamma(L)} e^{2s\varphi(t,L)} \left| \partial_x y (t,L)\right|^2 \ud t. 
$$
For all $s \geq \max\{ s_0(m) , 4  \| \partial_t v^*\|_{L^2(0,T; L^\infty(0,L))}/(\delta \sqrt{\beta a_{\inf}})$, we obtain 
$$
	\int_{-L}^L e^{2 s x}  |p - p^*|^2	\ud x
	\leq 
	C 
	 \int_{-\gamma(L)}^{\gamma(L)} e^{2s\varphi(t,L)} \left| \partial_x y (t,L)\right|^2 \ud t. 
$$
This finishes the proof of Theorem \ref{Thm-Lipschitz-stability} by recalling that $y = \partial_t (v - v^*)$. \hfill $\square$


\bibliographystyle{plain}
\bibliography{bibliography}

@misc{EIMO-2026-I,
	Author = {Ervedoza, S. and Imba, A. and Mercado, A. and Osses, A.},
	Title = {Observability of wave and plate equations with rough coefficients and interfaces: a multiplier approach}, 
	howpublished = {Submitted},
	Year={2026},
	url = {ArXiV??}
}

@article{Dehman-Erv-2017,
	Author = {Dehman, B. and Ervedoza, S.},
	Doi = {10.1016/j.crma.2017.03.011},
	Fjournal = {Comptes Rendus Math\'ematique. Acad\'emie des Sciences. Paris},
	Issn = {1631-073X},
	Journal = {C. R. Math. Acad. Sci. Paris},
	Mrclass = {93B07 (35L20 93C20)},
	Mrnumber = {3650374},
	Number = {5},
	Pages = {499--514},
	Title = {Observability estimates for the wave equation with rough coefficients},
	Url = {http://dx.doi.org/10.1016/j.crma.2017.03.011},
	Volume = {355},
	Year = {2017}
    }

@article{BaudouinDeBuhanErvedozaOsses2021,
	Author = {Baudouin, L. and de Buhan, M. and Ervedoza, S. and Osses, A.},
	Doi = {10.1137/20M1315798},
	Fjournal = {SIAM Journal on Numerical Analysis},
	Issn = {0036-1429},
	Journal = {SIAM J. Numer. Anal.},
	Language = {English},
	Number = {2},
	Pages = {998--1039},
	Title = {Carleman-based reconstruction algorithm for waves},
	Volume = {59},
	Year = {2021},
	Zbl = {1461.93213},
	Zbmath = {7340694},}

@article{LeRousseau-JDE-2007,
 author = {Le Rousseau, J.},
 title = {Carleman estimates and controllability results for the one-dimensional heat equation with {BV} coefficients},
 fjournal = {Journal of Differential Equations},
 journal = {J. Differ. Equations},
 issn = {0022-0396},
 volume = {233},
 number = {2},
 pages = {417--447},
 year = {2007},
 language = {English},
 doi = {10.1016/j.jde.2006.10.005},
 zbMATH = {5129693},
 Zbl = {1128.35020}
}

@book {lionsHUM,
	AUTHOR = {Lions, J.-L.},
	TITLE = {Contr\^{o}labilit\'{e} exacte, perturbations et stabilisation
		de syst\`emes distribu\'{e}s. {T}ome 1},
	SERIES = {Recherches en Math\'{e}matiques Appliqu\'{e}es [Research in
		Applied Mathematics]},
	VOLUME = {8},
	NOTE = {Contr\^{o}labilit\'{e} exacte. [Exact controllability],
		With appendices by E. Zuazua, C. Bardos, G. Lebeau and J.
		Rauch},
	PUBLISHER = {Masson, Paris},
	YEAR = {1988},
	PAGES = {x+541},
	ISBN = {2-225-81477-5},
	MRCLASS = {49E15 (35B37 49E25 73K10 93B05 93C20)},
	MRNUMBER = {953547},
	MRREVIEWER = {Ovidiu\ C\^{a}rj\u{a}},
}

@article {BIMO,
    AUTHOR = {Baudouin, L. and Imba, A. and Mercado, A. and Osses, A.},
     TITLE = {Lipschitz stability of an inverse problem of transmission
              waves with variable jumps},
   JOURNAL = {Inverse Problems},
  FJOURNAL = {Inverse Problems. An International Journal on the Theory and
              Practice of Inverse Problems, Inverse Methods and Computerized
              Inversion of Data},
    VOLUME = {41},
      YEAR = {2025},
    NUMBER = {4},
     PAGES = {Paper No. 045007, 35},
      ISSN = {0266-5611,1361-6420},
   MRCLASS = {35R30 (35K20)},
  MRNUMBER = {4882176},
MRREVIEWER = {Tran\ Ngoc\ Thach},
       DOI = {10.1088/1361-6420/adc0b6},
       URL = {https://doi.org/10.1088/1361-6420/adc0b6},
}

@article {baudouinGlobalCarlemanEstimate2007,
	AUTHOR = {Baudouin, L. and Mercado, A. and Osses, A.},
	TITLE = {A global {C}arleman estimate in a transmission wave equation
		and application to a one-measurement inverse problem},
	JOURNAL = {Inverse Problems},
	FJOURNAL = {Inverse Problems. An International Journal on the Theory and
		Practice of Inverse Problems, Inverse Methods and Computerized
		Inversion of Data},
	VOLUME = {23},
	YEAR = {2007},
	NUMBER = {1},
	PAGES = {257--278},
	ISSN = {0266-5611,1361-6420},
	MRCLASS = {35R30 (35B35 35L20)},
	MRNUMBER = {2302973},
	MRREVIEWER = {Alexey\ V.\ Borovskikh},
	DOI = {10.1088/0266-5611/23/1/014},
	URL = {https://doi.org/10.1088/0266-5611/23/1/014},
}

@book {bellassouedCarlemanEstimatesApplications2017,
	AUTHOR = {Bellassoued, M. and Yamamoto, M.},
	TITLE = {Carleman estimates and applications to inverse problems for
		hyperbolic systems},
	SERIES = {Springer Monographs in Mathematics},
	PUBLISHER = {Springer, Tokyo},
	YEAR = {2017},
	PAGES = {xii+260},
	ISBN = {978-4-431-56598-7; 978-4-431-56600-7},
	MRCLASS = {35-02 (58J45 74J25)},
	MRNUMBER = {3729280},
	MRREVIEWER = {Shitao\ Liu},
	DOI = {10.1007/978-4-431-56600-7},
	URL = {https://doi.org/10.1007/978-4-431-56600-7},
}

@article {benabdallahCarlemanEstimatesOnedimensional2007,
	AUTHOR = {Benabdallah, A. and Dermenjian, Y. and Le Rousseau, J.},
	TITLE = {Carleman estimates for the one-dimensional heat equation with
		a discontinuous coefficient and applications to
		controllability and an inverse problem},
	JOURNAL = {J. Math. Anal. Appl.},
	FJOURNAL = {Journal of Mathematical Analysis and Applications},
	VOLUME = {336},
	YEAR = {2007},
	NUMBER = {2},
	PAGES = {865--887},
	ISSN = {0022-247X,1096-0813},
	MRCLASS = {35K20 (35K55 35R30)},
	MRNUMBER = {2352986},
	MRREVIEWER = {Enno\ Pais},
	DOI = {10.1016/j.jmaa.2007.03.024},
	URL = {https://doi.org/10.1016/j.jmaa.2007.03.024},
}

@article{Castro-Zuazua-2003-I,
 author = {Castro, C. and Zuazua, E.},
 title = {Concentration and lack of observability of waves in highly heterogeneous media},
 fjournal = {Archive for Rational Mechanics and Analysis},
 journal = {Arch. Ration. Mech. Anal.},
 issn = {0003-9527},
 volume = {164},
 number = {1},
 pages = {39--72},
 year = {2002},
 language = {English},
 doi = {10.1007/s002050200202},
 zbMATH = {1837021},
 Zbl = {1016.35003}
}

@article{Castro-Zuazua-2003-II,
 author = {Castro, C. and Zuazua, E.},
 title = {Addendum to ``{Concentration} and lack of observability of waves in highly heterogeneous media''},
 fjournal = {Archive for Rational Mechanics and Analysis},
 journal = {Arch. Ration. Mech. Anal.},
 issn = {0003-9527},
 volume = {185},
 number = {3},
 pages = {365--377},
 year = {2007},
 language = {English},
 doi = {10.1007/s00205-006-0037-1},
 zbMATH = {5180779},
 Zbl = {1117.74027}
}

@article {fernandez2002null,
	AUTHOR = {Fern\'{a}ndez-Cara, E. and Zuazua, E.},
	TITLE = {On the null controllability of the one-dimensional heat equation with {BV} coefficients},
	NOTE = {Special issue in memory of Jacques-Louis Lions},
	JOURNAL = {Comput. Appl. Math.},
	FJOURNAL = {Computational \& Applied Mathematics},
	VOLUME = {21},
	YEAR = {2002},
	NUMBER = {1},
	PAGES = {167--190},
	ISSN = {1807-0302},
	MRCLASS = {93B05 (35K20)},
	MRNUMBER = {2009951},
	MRREVIEWER = {Marcelo\ M.\ Cavalcanti},
}

@article{BaudouinDeBuhanErvedoza,
	Author = {Baudouin, L. and De Buhan, M. and Ervedoza, S.},
	Coden = {CPDIDZ},
	Doi = {10.1080/03605302.2013.771659},
	Fjournal = {Communications in Partial Differential Equations},
	Issn = {0360-5302},
	Journal = {Comm. Partial Differential Equations},
	Mrclass = {93B07 (35R30 93C20)},
	Mrnumber = {3046295},
	Number = {5},
	Pages = {823--859},
	Title = {Global {C}arleman estimates for waves and applications},
	Url = {http://dx.doi.org/10.1080/03605302.2013.771659},
	Volume = {38},
	Year = {2013}}

@article{BaudouinDeBuhanErvedoza-2017,
 author = {Baudouin, L. and de Buhan, M. and Ervedoza, S.},
 title = {Convergent algorithm based on {Carleman} estimates for the recovery of a potential in the wave equation},
 fjournal = {SIAM Journal on Numerical Analysis},
 journal = {SIAM J. Numer. Anal.},
 issn = {0036-1429},
 volume = {55},
 number = {4},
 pages = {1578--1613},
 year = {2017},
 language = {English},
 doi = {10.1137/16M1088776},
 zbMATH = {6754160},
 Zbl = {1366.93070}
}

@article {le2011local,
	AUTHOR = {Le Rousseau, J. and Robbiano, L.},
	TITLE = {Local and global {C}arleman estimates for parabolic operators
		with coefficients with jumps at interfaces},
	JOURNAL = {Invent. Math.},
	FJOURNAL = {Inventiones Mathematicae},
	VOLUME = {183},
	YEAR = {2011},
	NUMBER = {2},
	PAGES = {245--336},
	ISSN = {0020-9910,1432-1297},
	MRCLASS = {35K20 (35A17 35B45 35H20 35S15 47G30)},
	MRNUMBER = {2772083},
	MRREVIEWER = {Anna\ L.\ Mazzucato},
	DOI = {10.1007/s00222-010-0278-3},
	URL = {https://doi.org/10.1007/s00222-010-0278-3},
}

@article{LernerLeRousseau-Anal-PDE-2013,
 author = {Le Rousseau, J. and Lerner, N.},
 title = {Carleman estimates for anisotropic elliptic operators with jumps at an interface},
 fjournal = {Analysis \& PDE},
 journal = {Anal. PDE},
 issn = {2157-5045},
 volume = {6},
 number = {7},
 pages = {1601--1648},
 year = {2013},
 language = {English},
 zbMATH = {6272159},
 Zbl = {1319.47038}
}

@book{FursikovImanuvilov,
 author = {Fursikov, A. V. and Imanuvilov, O. Yu.},
 title = {Controllability of evolution equations},
 fseries = {Lecture Notes Series, Seoul},
 series = {Lect. Notes Ser., Seoul},
 volume = {34},
 year = {1996},
 publisher = {Seoul: Seoul National Univ.},
 language = {English},
 zbMATH = {928680},
 Zbl = {0862.49004}
}

@article{Imanuvilov-2002,
 author = {Imanuvilov, O. Yu.},
 title = {On {Carleman} estimates for hyperbolic equations},
 fjournal = {Asymptotic Analysis},
 journal = {Asymptotic Anal.},
 issn = {0921-7134},
 volume = {32},
 number = {3-4},
 pages = {185--220},
 year = {2002},
 language = {English},
 zbMATH = {2066052},
 Zbl = {1050.35046}
}

@book{Lebeau-LeRousseau-Robbiano,
 author = {Le Rousseau, J. and Lebeau, G. and Robbiano, L.},
 title = {Elliptic {Carleman} estimates and applications to stabilization and controllability. {Volume} {I}. {Dirichlet} boundary conditions on {Euclidean} space},
 fseries = {Progress in Nonlinear Differential Equations and Their Applications},
 series = {Prog. Nonlinear Differ. Equ. Appl.},
 issn = {1421-1750},
 volume = {97},
 isbn = {978-3-030-88673-8; 978-3-030-88676-9; 978-3-030-88674-5},
 year = {2022},
 publisher = {Cham: Birkh{\"a}user},
 language = {English},
 doi = {10.1007/978-3-030-88674-5},
 zbMATH = {7414815},
 Zbl = {1497.35005}
}

@article{Zuazua-1993-IHP,
 author = {Zuazua, E.},
 title = {Exact controllability for semilinear wave equations in one space dimension},
 fjournal = {Annales de l'Institut Henri Poincar{\'e}. Analyse Non Lin{\'e}aire},
 journal = {Ann. Inst. Henri Poincar{\'e}, Anal. Non Lin{\'e}aire},
 issn = {0294-1449},
 volume = {10},
 number = {1},
 pages = {109--129},
 year = {1993},
 language = {English},
 doi = {10.1016/S0294-1449(16)30221-9},
 url = {https://eudml.org/doc/78296},
 zbMATH = {220434},
 Zbl = {0769.93017}
}

@article {baudouinCarlemanEstimatesWave2022,
	AUTHOR = {Baudouin, L. and Godoy, P. and Mercado, A.},
	TITLE = {Carleman estimates for the wave equation in heterogeneous
		media with non-convex interface},
	JOURNAL = {J. Differential Equations},
	FJOURNAL = {Journal of Differential Equations},
	VOLUME = {311},
	YEAR = {2022},
	PAGES = {1--28},
	ISSN = {0022-0396,1090-2732},
	MRCLASS = {35L10},
	MRNUMBER = {4354850},
	MRREVIEWER = {Ali\ Bentrad},
	DOI = {10.1016/j.jde.2021.12.001},
	URL = {https://doi.org/10.1016/j.jde.2021.12.001},
}

@article{Fanelli-Zuazua,
     author = {Fanelli, F. and Zuazua, E.},
     title = {Weak observability estimates for {1-D} wave equations with rough coefficients},
     journal = {Annales de l'I.H.P. Analyse non lin\'eaire},
     pages = {245--277},
     year = {2015},
     publisher = {Elsevier},
     volume = {32},
     number = {2},
     doi = {10.1016/j.anihpc.2013.10.004},
     mrnumber = {3325237},
     zbl = {1320.93027},
     language = {en},
     url = {https://www.numdam.org/articles/10.1016/j.anihpc.2013.10.004/}
}

@article{AlexImba2025,
    author = {Imba, A.},
    title = {Potential recovery in a one-dimensional wave equation with discontinuous main coefficient},
    journal = {Mathematical Control and Related Fields},
    volume = {15},
    number = {3},
    pages = {1085--1111},
    year = {2025},
    doi = {10.3934/mcrf.2024067}
}

@article{LouisRose2025,
    author = {Louis-Rose, C. and Perina, A. and Tebou, L.},
    title = {Carleman Estimates and Exact Controllability Results for a Transmission System of two Nonconservative wave Equations},
    journal = {Applied Mathematics \& Optimization},
    volume = {91},
    year = {2025},
    doi = {10.1007/s00245-025-10270-6}
}

@book{Tucsnak-Weiss-Book,
 author = {Tucsnak, M. and Weiss, G.},
 title = {Observation and control for operator semigroups},
 fseries = {Birkh{\"a}user Advanced Texts. Basler Lehrb{\"u}cher},
 series = {Birkh{\"a}user Adv. Texts, Basler Lehrb{\"u}ch.},
 issn = {1019-6242},
 isbn = {978-3-7643-8993-2; 978-3-7643-8994-9},
 year = {2009},
 publisher = {Basel: Birkh{\"a}user},
 language = {English},
 zbMATH = {5359001},
 Zbl = {1188.93002}
}

@incollection{ImanuvilovYamamoto2001,
  author    = {Imanuvilov, O. Yu. and Yamamoto, M.},
  title     = {Carleman estimate for a parabolic equation in {S}obolev spaces of negative order and its applications},
  booktitle = {Control of Nonlinear Distributed Parameter Systems},
  editor    = {Chen, Goong and Lasiecka, Irena and Zhou, Jianxin},
  series    = {Lecture Notes in Pure and Applied Mathematics},
  volume    = {218},
  publisher = {Marcel Dekker},
  address   = {New York},
  year      = {2001},
  pages     = {113--137}
}

@article{Klibanov2013,
  author  = {Klibanov, M. V.},
  title   = {Carleman estimates for global uniqueness, stability and numerical methods for coefficient inverse problems},
  journal = {Journal of Inverse and Ill-posed Problems},
  volume  = {21},
  number  = {4},
  pages   = {477--560},
  year    = {2013},
  doi     = {10.1515/jip-2012-0072},
  note    = {Preprint: arXiv:1210.1780}
}

@book{dautray2000mathematical5,
  author    = {Dautray, R. and Lions, J.-L.},
  title     = {Mathematical Analysis and Numerical Methods for Science and Technology: Volume 5: Evolution Problems I},
  publisher = {Springer-Verlag},
  address   = {Berlin, Heidelberg},
  year      = {2000},
  isbn      = {978-3-540-66101-5},
  doi       = {10.1007/978-3-642-51451-7}
}

@misc{puel2011global,
  author       = {Puel, J.-P.},
  title        = {Global Carleman inequalities for the wave equations and applications to controllability and inverse problems},
  howpublished = {Cours Udine Mod1-06-04-542968, Udine},
  year         = {2011},
  note         = {Lectures given at the CISM Advanced School}
}

@article{Imanuvilov_2003,
	doi = {10.1088/0266-5611/19/1/309},
	url = {https://doi.org},
	year = 2003,
	month = {feb},
	publisher = {{IOP} Publishing},
	volume = {19},
	number = {1},
	pages = {157--171},
	author = {Yu Imanuvilov, O. and Yamamoto, M.},
	title = {Determination of a coefficient in an acoustic equation with a single measurement},
	journal = {Inverse Problems}
}

@article{riahi2015stability,
  author    = {Riahi, B.},
  title     = {Stability estimate in determination of a coefficient in transmission wave equation by boundary observation},
  journal   = {Applicable Analysis},
  volume    = {94},
  number    = {12},
  pages     = {2421--2444},
  year      = {2015},
  publisher = {Taylor \& Francis},
  doi       = {10.1080/00036811.2014.981855}
}

@book{EvansGariepy2015,
  author    = {Evans, L. C. and Gariepy, R. F.},
  title     = {Measure Theory and Fine Properties of Functions},
  edition   = {Revised},
  series    = {Textbooks in Mathematics},
  publisher = {CRC Press},
  address   = {Boca Raton, FL},
  year      = {2015}
}

@article{IlmavirtaDeHoopKatsnelson2024,
  author    = {Ilmavirta, J. and de Hoop, M. V. and Katsnelson, V.},
  title     = {Spherically Symmetric Terrestrial Planets with Discontinuities Are Spectrally Rigid},
  journal   = {Communications in Mathematical Physics},
  volume    = {405},
  number    = {2},
  pages     = {31},
  year      = {2024},
  doi       = {10.1007/s00220-023-04892-6},
  url       = {https://doi.org/10.1007/s00220-023-04892-6}
}

@article{Herglotz1905,
  author  = {Herglotz, G.},
  title   = {{\"U}ber die {E}lastizit{\"a}t der {E}rde bei {B}er{\"u}cksichtigung ihrer variablen {D}ichte},
  journal = {Zeitschrift f{\"u}r Mathematik und Physik},
  volume  = {52},
  year    = {1905},
  pages   = {275--299}
}

@incollection{Stefanov2012Multiwave,
  author    = {Stefanov, P. and Uhlmann, G.},
  title     = {Multi-wave methods via ultrasound},
  booktitle = {Inside Out II},
  editor    = {Uhlmann, Gunther},
  series    = {MSRI Publications},
  volume    = {60},
  pages     = {271--323},
  publisher = {Cambridge University Press},
  year      = {2012}
}

\end{document}